\documentclass{article}
\usepackage[utf8]{inputenc}
\usepackage[11pt]{extsizes}
\usepackage{amsthm}
\usepackage{amsmath}
\usepackage{yfonts}
\usepackage{xfrac} 
\usepackage{float}
\usepackage[english]{babel}
\usepackage{comment}
\usepackage{graphicx}
\usepackage{amsfonts}
\theoremstyle{definition}
\newtheorem{definition}{Definition}
\theoremstyle{theorem}

\newtheorem{theorem}{Theorem}

\newtheorem{lemma}{Lemma}
\newtheorem{proposition}{Proposition}
\newtheorem{corollary}{Corollary}
\theoremstyle{definition}
\newtheorem{example}{Example}
\usepackage{amsmath}
\usepackage{color}
\usepackage{pgfplots}
\usepackage{faktor}
\usepackage{enumerate}
\makeatletter
\newcommand{\dynscriptsize}{\check@mathfonts\fontsize{\sf@size}{\z@}\selectfont}
\makeatother
\newcommand\textunderset[2]{%
  \leavevmode
  \vtop{\offinterlineskip
    \halign{%
      \hfil##\hfil\cr 
      \strut#2\cr
      \noalign{\kern-.3ex}
      \dynscriptsize\strut#1\cr
    }%
  }%
}
\newcommand\textoverset[2]{%
  \leavevmode
  \vbox{\offinterlineskip
    \halign{%
      \hfil##\hfil\cr 
      \dynscriptsize\strut#1\cr
      \noalign{\kern-.3ex}
      \strut#2\cr
    }%
  }%
}
\usepackage{multirow}

\title{Fractional Relative Perturbations and the Maximal Class of Functions for the Lifshits--Krein Trace Formula}

\author{A.~Aleksandrov, V.~Peller, and I.~Zhukov}

\date{}

\begin{document}

\maketitle
\begin{abstract}
We consider self-adjoint perturbations satisfying
$K(A+\mathrm{i}I)^{-\alpha}\in\boldsymbol S_1$ for $0<\alpha<1$.
Under this condition, we establish the Lifshits--Krein trace formula.
We characterize the maximal class of continuous functions for which
the formula holds for every such perturbation.
We determine the optimal weight for the integrability of the spectral
shift function. We also prove that the relative perturbation condition is stable
along the path $A+tK$ in every Schatten class $\boldsymbol S_p$,
$0<p<\infty$.
We obtain an explicit formula for the derivative of the weighted
perturbation in that class.
\end{abstract}
\section{Introduction}

\begingroup
  \renewcommand{\thefootnote}{}
  \footnotetext{The work of I.~Zhukov was supported by the Ministry of Science
  and Higher Education of the Russian Federation
  (agreement 075-15-2025-344 dated 29/04/2025 for
  Saint Petersburg Leonhard Euler International Mathematical Institute
  at PDMI RAS).}
\endgroup

One problem in spectral perturbation theory is to determine the trace of the difference
\[
f(B)-f(A),
\]
where $A$ and $B=A+K$ are self-adjoint operators and $K$ is a perturbation of $A$.
In quantum mechanics these operators may represent the unperturbed and perturbed Hamiltonians.
If their spectra are discrete, the trace of the difference gives the total change in the values of $f$ at the energy levels.
The difference \(f(B)-f(A)\) can belong to the trace class even when neither \(f(A)\) nor \(f(B)\) does.
The problem is to find conditions on the perturbation \(K\) and the function \(f\) under which
\(f(B)-f(A)\) belongs to the trace class, and to obtain a formula for its trace.

In the classical setting the perturbation itself is assumed to belong to the trace class,
\[
K=B-A\in\boldsymbol S_1,
\]
where $\boldsymbol S_1$ denotes the trace class. The problem goes back to Lifshits and Krein.
For every such pair of self-adjoint operators there is a unique real-valued integrable function
$\xi_{B,A}$ such that, for sufficiently regular functions $f$, the Lifshits--Krein trace formula holds:
\begin{equation}
\operatorname{Tr}\bigl(f(B)-f(A)\bigr)
=
\int_{\mathbb R}f'(x)\xi_{B,A}(x)\,dx.
\label{eq:intro-trace-formula}
\end{equation}
The function $\xi_{B,A}$ is called the \textit{spectral shift function}. It is determined by the
pair $A,B$ and is independent of $f$. A single spectral shift function thus gives the traces of the differences
for a whole class of functions of the unperturbed and perturbed operators (see~\cite{AP16,Pe16}).

A separate question is to determine the functions \(f\) for which the Lifshits--Krein trace formula holds.
Even when $B-A$ belongs to the trace class, the Lipschitz condition on $f$ does not imply that
$f(B)-f(A)$ belongs to the trace class. One is thus led to seek the maximal class of functions for
which the trace formula holds for all pairs of self-adjoint operators with trace class difference.
V.~V.~Peller proved in~\cite{Pe16} that this is precisely the class of operator Lipschitz functions.

The assumption that the perturbation itself is of trace class excludes many problems involving
functions of differential operators. For example, on an infinite-dimensional space the constant
perturbation $K=cI$, $c\neq0$, is not compact. Nevertheless, $f(A+K)-f(A)$ can belong to the trace class.
It is therefore natural to seek conditions for \(f(A+K)-f(A)\) to belong to the trace class
in terms of the properties of \(K\) relative to the unperturbed operator \(A\).

The perturbation \(B-A\) can also be unbounded. Birman and Solomyak~\cite{BS89}
considered such perturbations in their study of fractional powers of positive self-adjoint operators.
They investigated differences of the form
\[
B^\gamma-A^\gamma,\qquad 0<\gamma<1.
\]
The following special case of their result is relevant here. If \(A\) and \(B\) are positive definite,
then \(B^\gamma-A^\gamma\) belongs to the trace class whenever the following operator does:
\[
B^{-(1-\gamma)/2}(B-A)A^{-(1-\gamma)/2}.
\]
Thus \(B-A\) itself need not belong to the trace class. It suffices that the product obtained by
multiplying on the left and on the right by the indicated fractional powers be of trace class.
The exponents in these factors depend on the exponent $\gamma$ of the function under consideration.
With $\alpha=1-\gamma$, the factors corresponding to the difference $B^{1-\alpha}-A^{1-\alpha}$
are $B^{-\alpha/2}$ and $A^{-\alpha/2}$.

Consider a simple example of the trace of a difference of fractional powers. Let $A$ be the
operator $-d^2/dx^2$ in $L^2(0,\pi)$ with Dirichlet boundary conditions, and let $B=A+cI$, where $c>0$.
The eigenvalues of $A$ are $n^2$, $n\geq1$, and those of $B$ are $n^2+c$. For $0<\gamma<1$,
the difference $B^\gamma-A^\gamma$ is positive and diagonal in a common eigenbasis.
Consequently, \(B^\gamma-A^\gamma\) belongs to the trace class if and only if its singular values are summable, i.e.,
\[
\sum_{n=1}^{\infty}
\bigl((n^2+c)^\gamma-n^{2\gamma}\bigr)<\infty.
\]
When this series converges, its sum is the trace of \(B^\gamma-A^\gamma\), although \(A^\gamma\)
and \(B^\gamma\) are both unbounded.

For large $n$ we have
\[
(n^2+c)^\gamma-n^{2\gamma}
\sim \gamma c\,n^{2\gamma-2}.
\]
Hence $B^\gamma-A^\gamma$ belongs to the trace class if and only if $\gamma<1/2$.
Put $\alpha=1-\gamma$. The trace class condition then takes the form
\[
  \sum_{n=1}^{\infty} c\,n^{-2\alpha}<\infty.
\]
Thus, at high energy levels, the change in the fractional power due to the perturbation $c$
decays at the rate $n^{-2\alpha}$. Here the function under consideration determines the exponent $\alpha$.

This condition has an operator interpretation. Let $e_n(x)=\sqrt{2/\pi}\sin(nx)$, $n\ge1$,
be the normalized eigenfunctions of~$A$. Since $Ae_n=n^2e_n$, we have
\[
  A^{-\alpha}e_n=n^{-2\alpha}e_n.
\]
Thus for $K=cI$ we have
\[
KA^{-\alpha}e_n=c\,n^{-2\alpha}e_n,
\]
and convergence of the series is equivalent to
\[
KA^{-\alpha}\in\boldsymbol S_1.
\]
Consequently, in this model,
\[
B^\gamma-A^\gamma\in\boldsymbol S_1
\quad\Longleftrightarrow\quad
KA^{-(1-\gamma)}\in\boldsymbol S_1.
\]
This explains the negative fractional power in the condition on the perturbation.
It accounts for the change in the values of $x^\gamma$ at high energy levels.

In this example $A$ is positive and its spectrum is bounded away from zero, so that
$A^{-\alpha}$ is bounded. An arbitrary self-adjoint operator need not have this property.
To retain the same normalization for large spectral values and avoid the singularity at zero,
we replace $A^{-\alpha}$ by $(A+\mathrm iI)^{-\alpha}$.

This leads to the condition
\begin{equation}
K(A+\mathrm iI)^{-\alpha}\in\boldsymbol S_1,
\qquad 0<\alpha<1.
\label{eq:intro-fractional-condition}
\end{equation}
Here the perturbation $K$ is multiplied by an operator that reduces the contribution
from large spectral values of $A$. We assume that
\[
\operatorname{Dom}\bigl((A^2+I)^{\alpha/2}\bigr)
\subset\operatorname{Dom}K.
\]

In the model above we have
\[
\bigl\|K(A+\mathrm iI)^{-\alpha}\bigr\|_{\boldsymbol S_1}
=
c\sum_{n=1}^{\infty}(n^4+1)^{-\alpha/2},
\]
so that condition~\eqref{eq:intro-fractional-condition} holds precisely when $\alpha>1/2$.
This agrees with the condition $\gamma<1/2$ obtained for $B^\gamma-A^\gamma$.

For noncommuting operators this conclusion can no longer be obtained by a calculation in a
common eigenbasis. The general problem is to determine the functions \(f\) for which condition~\eqref{eq:intro-fractional-condition}
implies that \(f(A+K)-f(A)\) belongs to the trace class, and to obtain a trace formula for these functions.

\subsection{Previous work}
\label{subsec:literature-review}

In his original formulation, Lifshits~\cite{L52} considered the change in the free energy of a
crystal upon the introduction of an impurity. In operator terms, this change is given by the trace
of \(f(B)-f(A)\), where \(A\) and \(B\) are the Hamiltonians of the crystal without and with the
impurity, respectively. Lifshits expressed this trace in terms of a spectral shift function determined
by the pair \(A,B\) and independent of \(f\).
In 1953 Krein~\cite{Kr53} gave a rigorous treatment of trace class perturbations and proved the
existence of an integrable spectral shift function. He established the trace formula under
assumptions on the function that allow the use of the Fourier transform. The integral on the
right-hand side, however, was meaningful for a wider class of functions than those for which the
operator difference was known to belong to the trace class. For which functions \(f\) does
\(f(B)-f(A)\) belong to the trace class and does formula~\eqref{eq:intro-trace-formula} hold for every such pair?
In the fractional setting the same question arises under a different assumption on the perturbation.
One must also determine the corresponding weight for the integrability of the spectral shift function.

The divided difference of a function occurs in the formula of Daletskii and S.~G.~Krein~\cite{DK56}
for the derivative of a function of a Hermitian operator. Birman and Solomyak~\cite{BS66,BS67}
subsequently represented the difference of functions of operators as a double operator integral
whose kernel is the same divided difference. This representation gives conditions on the function
under which a trace class perturbation produces a trace class difference.

Farforovskaya~\cite{F72} showed that the Lipschitz condition alone does not suffice.
In her example \(B-A\) belongs to the trace class, whereas \(f(B)-f(A)\) does not.
Since \(f\) is Lipschitz and \(\xi_{B,A}\in L^1(\mathbb R)\), the integral on the right-hand side
of~\eqref{eq:intro-trace-formula} converges absolutely, although the trace on the left-hand side is undefined.
Thus boundedness of the scalar derivative does not characterize the functions for which the
trace formula holds. In our setting a similar distinction arises between boundedness of
$(1+x^2)^{\alpha/2}f'(x)$ and a multiplier condition on the weighted divided difference.
The former is consistent with the weight in the scalar integral. Showing that the operator
difference belongs to the trace class for every admissible pair requires a separate argument.

In their paper on the spectral shift function~\cite{BS72}, Birman and Solomyak also derived the
trace formula by differentiating along the path $A_t=A+tK$. The derivative of the operator
function is expressed as a double operator integral. On taking the trace, only the values of the
kernel on the diagonal enter the formula. Integration in the parameter gives the spectral shift
measure. This approach separates the construction of the measure from the proof of its absolute
continuity. We proceed in the same way. Stability of the fractional relative condition allows us
to apply the derivative formula at every point of the path. Absolute continuity then follows by
comparison with the trace formula for pairs with trace class resolvent difference.

Further information about the function comes from Peller's work on Hankel operators~\cite{Pe85, Peller1990}.
Using the trace class criterion for Hankel operators, Peller obtained a necessary condition on
\(f\). If \(f(B)-f(A)\) belongs to the trace class for every pair of self-adjoint operators \(A,B\)
with trace class difference \(B-A\), then \(f\) belongs locally to the Besov space
\(B^1_{1,1}(\mathbb R)\). A sufficient condition is that \(f\) belong to
\(B^1_{\infty,1}(\mathbb R)\). Peller~\cite{Pe16} later characterized all functions for which
the Lifshits--Krein trace formula holds for every such pair. They are precisely the operator
Lipschitz functions on \(\mathbb R\). For the fractional condition on the perturbation, we
characterize the corresponding class in terms of the weighted divided difference and derive
sufficient conditions from this characterization.

The 1989 paper of Birman and Solomyak~\cite{BS89}, discussed above, addresses the question of
which condition on \(B-A\) ensures that \(B^\gamma-A^\gamma\) belongs to the trace class.
As noted at the beginning of the introduction, it suffices that
\(B^{-(1-\gamma)/2}(B-A)A^{-(1-\gamma)/2}\) belong to the trace class. The result also holds
for noncommuting positive definite operators \(A\) and \(B\). Here the function \(f(t)=t^\gamma\)
determines the exponents in the hypothesis on the perturbation. In this paper we fix the
exponent \(\alpha\) in the hypothesis and characterize all functions \(f\) for which
\(f(B)-f(A)\) belongs to the trace class and the trace formula holds under this hypothesis.

In 1984 Koplienko~\cite{Kop84} established a trace formula for self-adjoint Hilbert--Schmidt
perturbations. For such a perturbation the difference $f(A+K)-f(A)$ need not belong to the
trace class. Koplienko showed that for suitable functions $f$ the remainder obtained by subtracting
the term linear in $K$ from this difference belongs to the trace class. Its trace is expressed in
terms of the second derivative of $f$ and an integrable spectral shift function of order two.

In 2013 Potapov, Skripka, and Sukochev~\cite{PSS13} extended Koplienko's formula to
self-adjoint perturbations of class $\boldsymbol S_n$ for $n\geq 3$. In this case the terms in
the perturbation expansion through order~$n-1$ are subtracted from the difference $f(A+K)-f(A)$.
The trace of the resulting operator is expressed in terms of the $n$th derivative of~$f$ and
an integrable spectral shift function of order~$n$. Using estimates for multiple operator
integrals, the authors showed that the $L^1$ norm of the spectral shift function does not exceed
$C_n\|K\|_{\boldsymbol S_n}^n$.

In this paper we prove for every $0<p<\infty$ that the condition
$K(A+iI)^{-\alpha}\in\boldsymbol S_p$ is preserved when $A$ is replaced by $A+tK$.
Moreover, the map $t\mapsto K(A+tK+iI)^{-\alpha}$ is locally Lipschitz and differentiable
in $\boldsymbol S_p$. For $p=1$ we establish a trace formula for the first difference $f(A+K)-f(A)$.

Peller~\cite{Pe16} solved Krein's problem on the maximal class of functions for the first-order
trace formula in 2016. It was already known that the difference of functions of operators belongs
to the trace class for all self-adjoint trace class perturbations if and only if the function is
operator Lipschitz. Peller proved that this necessary condition also suffices for the trace
formula itself. Thus the difference belongs to the trace class and its trace is represented by
a single spectral shift function on the same maximal class. We also treat these two questions
separately. We first obtain the weighted trace formula under a multiplier condition. A criterion
for the difference to belong to the trace class for all admissible pairs then shows that the
condition is necessary. For continuous functions, the criterion in~\cite{AP16} is the starting
point for the proof of its fractional analogue.

In 2018 Chattopadhyay and Skripka~\cite{CS18} obtained trace formulas under relative conditions
on the perturbation. For the first-order formula they assumed that the product of the perturbation
and the resolvent of the unperturbed operator belongs to the trace class. The perturbation itself
may be noncompact, which is important in applications to differential operators. They showed that
under this assumption the spectral shift function is integrable with weight $(1+|x|)^{-1}$.
Here we use a fractional power of the resolvent with exponent $0<\alpha<1$. If $K(A+iI)^{-\alpha}$
belongs to the trace class, the spectral shift function is integrable with weight $(1+x^2)^{-\alpha/2}$.

The relative trace class condition considered by Chattopadhyay and Skripka~\cite{CS18} implies
that the resolvents of the unperturbed and perturbed operators have trace class difference.
For pairs with trace class resolvent difference, Malamud, Neidhardt, and Peller~\cite{MNP19}
established a trace formula for resolvent operator Lipschitz functions. In proving our formula
we use their theorem to establish the absolute continuity of the spectral shift measure. Our
estimate with weight $(1+x^2)^{-\alpha/2}$ uniquely determines the additive constant in the
spectral shift function.

Van Nuland and Skripka~\cite{vNS22} considered a relative condition on the perturbation in
connection with higher-order trace formulas. For a bounded self-adjoint perturbation~$V$
satisfying $V(H-\mathrm iI)^{-1}\in\boldsymbol S_n$, they obtained a trace formula of order~$n$
and proved weighted integrability of a real-valued spectral shift function.

Aleksandrov and Peller~\cite{AP25} studied the trace formula for relatively trace class
perturbations. They showed that a continuous function $f$ on $\mathbb R$ is relatively operator
Lipschitz if and only if $f(B)-f(A)$ belongs to the trace class for every pair of self-adjoint
operators $A$ and $B=A+K$ satisfying $K(A+\mathrm iI)^{-1}\in\boldsymbol S_1$. They proved
the trace formula for all functions in this class. Integrability of the spectral shift function
with weight $(1+|x|)^{-1}$ was established earlier by Chattopadhyay and Skripka~\cite{CS18}.

In this paper we assume that $K(A+\mathrm iI)^{-\alpha}\in\boldsymbol S_1$ for $0<\alpha<1$.
This implies that the perturbation is relatively trace class, so the theorem of Aleksandrov
and Peller~\cite{AP25} applies to such pairs. We ask how the exponent~$\alpha$ determines the
class of functions for which the trace formula holds and the weight with which the spectral
shift function is integrable.

\section{Main results}
\label{sec:fractional-main-results}

Our main results are as follows.

\begin{enumerate}
\item For $0<\alpha\leq1$ and $0<p<\infty$, the condition
$K(A+\mathrm i I)^{-\alpha}\in\boldsymbol S_p$ implies that
$K(A+tK+\mathrm i I)^{-\alpha}\in\boldsymbol S_p$ for all $t\in\mathbb R$ (Theorem~1).
\item The map $t\mapsto K(A+tK+\mathrm i I)^{-\alpha}$ is locally Lipschitz and
differentiable in $\boldsymbol S_p$ (Theorem~2).

\item For $0<\alpha<1$ we establish the Lifshits--Krein trace formula for perturbations
satisfying $K(A+\mathrm i I)^{-\alpha}\in\boldsymbol S_1$. It expresses the trace of
$f(A+K)-f(A)$ in terms of the spectral shift function (Theorem~3).

\item For each $0<\alpha<1$ we characterize the maximal class of continuous functions $f$
for which the Lifshits--Krein trace formula holds for every perturbation satisfying
$K(A+\mathrm i I)^{-\alpha}\in\boldsymbol S_1$. A function belongs to this class if and only if
$f(A+K)-f(A)$ belongs to the trace class for every such perturbation. Membership is characterized
by a condition on the weighted divided difference of $f$ (Theorem~4).

\item The spectral shift function is integrable with weight $(1+x^2)^{-\alpha/2}$.
We characterize all nonnegative locally integrable weights for which this integrability holds
for every admissible pair (Theorem~5).

\item We describe the class $\mathrm{ROL}_\alpha$ in terms of bounded operator Lipschitz functions.
We obtain examples of unbounded functions in this class and a sufficient condition for membership
in terms of a Besov space (Theorem~6).
\end{enumerate}

Table~\ref{tab:fractional-main-scale} shows how the condition on the perturbation, the class of
functions in the trace formula, and the weight for the spectral shift function depend on $\alpha$.
The notation $\langle x\rangle$ and $\langle A\rangle$ is introduced in Section~3.
The class $\mathrm{ROL}_\alpha$ is characterized by the relative operator Lipschitz inequality in Theorem~4.

\begin{table}[htbp]
\centering
\caption{Function classes in the trace formula and weights for the integrability of the spectral shift function}
\label{tab:fractional-main-scale}
\begin{tabular}{@{}c l c c@{}}
\hline
$\alpha$ & Condition on the perturbation & Function class & Weight \\
\hline
$0$ & $K\in\boldsymbol S_1$
    & $\mathrm{OL}$ & $1$ \\
$0<\alpha<1$ & $K\langle A\rangle^{-\alpha}\in\boldsymbol S_1$
    & $\mathrm{ROL}_{\alpha}$ & $\langle x\rangle^{-\alpha}$ \\
$1$ & $K\langle A\rangle^{-1}\in\boldsymbol S_1$
    & $\mathrm{ROL}$ & $\langle x\rangle^{-1}$ \\
\hline
\end{tabular}
\end{table}

\section{Notation and definitions}

Let $\mathcal{H}$ be a complex separable Hilbert space, let $A$ be a self-adjoint operator in $\mathcal{H}$,
and let $K$ be a self-adjoint operator such that $\textnormal{Dom} (A) \subset \textnormal{Dom}(K)$. For $t\in\mathbb R$ put $A_t=A+tK$.
We denote the trace class by $S_1$. For $x\in\mathbb R$ put $\langle x\rangle=(1+x^2)^{1/2}$.
For a self-adjoint operator $T$ we write $\langle T\rangle=(I+T^2)^{1/2}$. Following \cite{birman2012spectral}, we say that $K$
is \textit{dominated by} $A$ if there is a constant \(C>0\) such that
$$\lVert Kv\rVert \le C\bigl(\lVert v\rVert+\lVert Av\rVert\bigr),
\;\;\; v\in\operatorname{Dom}A.$$
The operator $K$ is \textit{relatively bounded with respect to} $A$ if there are constants $c,d>0$ such that
\begin{equation}
\lVert Kv\rVert \le c\lVert v\rVert+d\lVert Av\rVert,
\;\;\; v\in\operatorname{Dom}A..
\label{eq:relative-bound}
\end{equation}
If in~\eqref{eq:relative-bound} we can take $d\in(0,1)$, we say that $K$ is \textit{strictly dominated by} $A$.
If, moreover, for each $\varepsilon>0$ there exists $c_{\varepsilon}>0$ such that
\[||Kv||\leq c_{\varepsilon}||v||+ \varepsilon||Av||, \; \forall v\in \textnormal{Dom} A,\]
then $K$ is said to be \textit{infinitesimally $A$-bounded}.

Let $0<p<\infty$. For a compact operator $T$, let $s_n(T)$ denote its singular values,
arranged in nonincreasing order and repeated according to multiplicity.
The class $\boldsymbol S_p$ consists of the compact operators $T$ for which
\[
  \lVert T\rVert_{\boldsymbol S_p}
  := \left(\sum_{n=1}^{\infty} s_n(T)^p\right)^{1/p}<\infty.
\]
This is a norm for $p\ge1$ and a quasi-norm for $0<p<1$.
In the latter case local Lipschitz continuity of a map with values in $\boldsymbol S_p$ is understood
with respect to this quasi-norm.

Suppose that $0<\alpha\le1$ and $\operatorname{Dom}(|A|^\alpha)\subseteq\operatorname{Dom}K$.
We call the self-adjoint operator $K$ an \textit{$\alpha$-relative perturbation of class $\boldsymbol S_p$} of $A$ if
\[
  K(A+\mathrm iI)^{-\alpha}\in\boldsymbol S_p.
\]

\section{Stability of \(\alpha\)-relative perturbations of class \(\boldsymbol S_p\)}

In deriving the trace formula we follow the approach of Birman and Solomyak in~\cite{BS72}.
Put $A_t=A+tK$. To compute the trace of $f(A+K)-f(A)$, we integrate the derivative of $t\mapsto\operatorname{Tr}(f(A_t)-f(A))$ over $[0,1]$.
For this we need the perturbation $K$ to satisfy the relative condition with respect to
each operator $A_t$, $t \in [0,1]$. The following theorem shows that it suffices to check this
condition at $t=0$.

\begin{theorem}
Let $0<\alpha\leq1$, $0<p<\infty$, $A=A^*$ and $K=K^*$. Suppose that $
\operatorname{Dom}|A|^\alpha
\subset
\operatorname{Dom}K
$ and $K(A+\mathrm i I)^{-\alpha}
\in\boldsymbol S_p$.
Then the following assertions hold for every $t\in\mathbb R$.

\begin{enumerate}
\item
The operator $A_t$ is self-adjoint and $\operatorname{Dom}A_t=\operatorname{Dom}A$.
\item
For every $0\leq\beta\leq1$ we have $\operatorname{Dom}\bigl((A_t+\mathrm i I)^\beta\bigr)
=
\operatorname{Dom}\bigl((A+\mathrm i I)^\beta\bigr)$.
\item $K(A_t+\mathrm i I)^{-\alpha}
\in\boldsymbol S_p$.
\end{enumerate}

Moreover, for every compact interval $J\subset\mathbb R$ we have
\[
\sup_{t\in J}
\bigl\|
K(A_t+\mathrm i I)^{-\alpha}
\bigr\|_{\boldsymbol S_p}
<\infty. 
\]
\end{theorem}

When $A$ is replaced by $A_t=A+tK$, condition $K(A+\mathrm iI)^{-\alpha}\in\boldsymbol S_p$ continues to hold with the same exponents
$\alpha$ and $p$. For $\alpha=p=1$, Aleksandrov and Peller~\cite{AP25} proved this stability of the
relative trace class condition. For $\alpha=1$ and $1\leq p<\infty$, van Nuland and Skripka~\cite{vNS22}
obtained the estimate for bounded self-adjoint perturbations.
Theorem~1 also covers fractional powers $0<\alpha<1$ and the range $0<p<1$, and the perturbation
$K$ itself may be unbounded. For $p=1$ the trace norm of $K(A_t+\mathrm iI)^{-\alpha}$ is bounded on $[0,1]$.
We use this bound in the proof of the trace formula when we integrate with respect to $t$
the derivative of the trace of $f(A_t)-f(A)$.

We prepare the proof of Theorem~1 with several lemmas.
First we show that condition $K(A+\mathrm iI)^{-\alpha}\in\boldsymbol S_p$ continues to hold when $\alpha$ is replaced by any
exponent $\beta\geq\alpha$. Taking $\beta=1$ will then give $K(A+\mathrm iI)^{-1}\in\boldsymbol S_p$.

\begin{lemma}
\label{lem:monotonicity-alpha}
Let $0<\alpha\leq\beta,\;
0<p<\infty$ and suppose that $K(A+\mathrm i I)^{-\alpha}
\in \boldsymbol S_p$.
Then $K(A+\mathrm i I)^{-\beta}
\in \boldsymbol S_p$ and
\[
\bigl\|K(A+\mathrm i I)^{-\beta}\bigr\|_{\boldsymbol S_p}
\leq
\bigl\|K(A+\mathrm i I)^{-\alpha}\bigr\|_{\boldsymbol S_p}.
\]
\end{lemma}

\begin{proof}
Since $\beta\geq\alpha$, we have
\[
\operatorname{Dom}|A|^\beta
\subset
\operatorname{Dom}|A|^\alpha
\subset
\operatorname{Dom}K.
\]
Thus the operators $K(A+\mathrm i I)^{-\alpha}$ and $K(A+\mathrm i I)^{-\beta}$ are well defined. We have
\[
(A+\mathrm i I)^{-\beta}
=
(A+\mathrm i I)^{-\alpha}
(A+\mathrm i I)^{\alpha-\beta}.
\]
Consequently,
\[
K(A+\mathrm i I)^{-\beta}
=
K(A+\mathrm i I)^{-\alpha}
(A+\mathrm i I)^{\alpha-\beta}.
\]
For $\alpha-\beta\leq0$, the operator $(A+\mathrm i I)^{\alpha-\beta}$ is bounded. Indeed, put $\delta=\beta-\alpha\geq0$.
The spectral theorem gives
\[
(A+\mathrm i I)^{\alpha-\beta}
=
(A+\mathrm i I)^{-\delta}
=
\int_{\mathbb R}
(x+\mathrm i)^{-\delta}\,dE_A(x).
\]
Since
\[
\bigl|(x+\mathrm i)^{-\delta}\bigr|
=
(1+x^2)^{-\delta/2}
\leq1,
\; x\in\mathbb R,
\]
the operator $(A+\mathrm i I)^{\alpha-\beta}$ is bounded and
\[
\bigl\|(A+\mathrm iI)^{\alpha-\beta}\bigr\|
 = \sup_{x\in\sigma(A)} |x+\mathrm i|^{\alpha-\beta}
 \le 1.
\]
because $|x+\mathrm i|\geq1$.
The classes $\boldsymbol S_p$ are two-sided operator ideals. Hence $K(A+\mathrm i I)^{-\beta}
\in \boldsymbol S_p$ and
\[
\begin{split}
\bigl\|K(A+\mathrm i I)^{-\beta}\bigr\|_{\boldsymbol S_p}
&\leq
\bigl\|K(A+\mathrm i I)^{-\alpha}\bigr\|_{\boldsymbol S_p}
\bigl\|(A+\mathrm i I)^{\alpha-\beta}\bigr\|
\leq\bigl\|K(A+\mathrm i I)^{-\alpha}\bigr\|_{\boldsymbol S_p}.
\end{split}
\]
\end{proof}

Taking $\beta=1$ in Lemma~1 gives $K(A+\mathrm iI)^{-1}\in\boldsymbol S_p$.
In particular, $K(A+\mathrm iI)^{-1}$ is compact, and the following lemma applies.

\begin{lemma}
\label{lem:relative-compact-infinitesimal}
Let $A=A^*$ and let $K$ be a closed operator such that $\operatorname{Dom}A\subset\operatorname{Dom}K$.
Suppose that $K(A+\mathrm i I)^{-1}$ is compact. Then for each $\varepsilon>0$ there exists $c_\varepsilon>0$ such that
\[
\|Ku\|
\leq
\varepsilon\|Au\|+c_\varepsilon\|u\|,
\qquad
u\in\operatorname{Dom}A.\]
\end{lemma}
For self-adjoint $K$ this assertion was proved in~\cite{AP25}.
The proof given there uses only the compactness of $K(A+\mathrm{i}I)^{-1}$ and applies under the hypotheses
of Lemma~2. By Lemma~2, $K$ is infinitesimally $A$-bounded.
We use this property to prove that $A_t=A+tK$ is self-adjoint on $\operatorname{Dom}A$ and to compare the
graph norms of $A$ and $A_t$.

\begin{lemma}
\label{lem:graph-norm-equivalence}
Suppose that $K=K^*$ is infinitesimally $A$-bounded. Then for every $t\in\mathbb R$ the operator
$A_t=A+tK$ is self-adjoint on $\operatorname{Dom}A$. For every compact interval $J\subset\mathbb R$ there are constants
$c_J>0
\text{ and }
C_J>0$ such that
\[
c_J\|(A+\mathrm i I)u\|
\leq
\|(A_t+\mathrm i I)u\|
\leq
C_J\|(A+\mathrm i I)u\|
\]
for all $t\in J$ and all $u\in\operatorname{Dom}A$.
\end{lemma}

\begin{proof}
Let $J\subset\mathbb R$ be a compact interval and put $M_J:=\sup_{t\in J}|t|$. The assertion is immediate if $M_J=0$.
Suppose that $M_J>0$. Since $K$ is infinitesimally $A$-bounded, we can choose $a,b>0$ such that
\[
\|Ku\|
\leq
a\|u\|+b\|Au\|,
\qquad
u\in\operatorname{Dom}A,
\]
and $M_Jb<1$. For $t\in J$ we have
\[
\|tKu\|
\leq
M_Ja\|u\|+M_Jb\|Au\|.
\]
Thus the relative $A$-bound of $tK$ is less than one.
Since $tK$ is symmetric on $\operatorname{Dom}A$, the Kato--Rellich theorem implies that $A_t=A+tK$
is self-adjoint on $\operatorname{Dom}A$. We prove that the graph norms are uniformly equivalent. We have
\[
\|A_tu\|
\leq
\|Au\|+|t|\|Ku\|
\leq
(1+M_Jb)\|Au\|+M_Ja\|u\|.
\]
Hence there is a constant $C'_J>0$ such that
\[
\|u\|+\|A_tu\|
\leq
C'_J\bigl(\|u\|+\|Au\|\bigr).
\]
For the reverse inequality we use the identity
\[
Au=A_tu-tKu.
\]
Then
\[
\|Au\|
\leq
\|A_tu\|+|t|\|Ku\|
\leq
\|A_tu\|+M_Ja\|u\|+M_Jb\|Au\|.
\]
It follows that
\[
(1-M_Jb)\|Au\|
\leq
\|A_tu\|+M_Ja\|u\|,
\]
that is,
\[
\|Au\|
\leq
\frac1{1-M_Jb}\|A_tu\|
+
\frac{M_Ja}{1-M_Jb}\|u\|.
\]
Hence there exists $c'_J>0$ such that
\[
c'_J\bigl(\|u\|+\|Au\|\bigr)
\leq
\|u\|+\|A_tu\|.
\]
For any self-adjoint operator $T$ and any $u\in\operatorname{Dom}T$, we have
\[
\|(T+\mathrm i I)u\|^2
=
\|Tu\|^2+\|u\|^2.
\]
Moreover,
\[
\|(T+\mathrm i I)u\|
\leq
\|Tu\|+\|u\|
\leq
\sqrt2\,\|(T+\mathrm i I)u\|.
\]
Thus the equivalence of the norms $\|u\|+\|Au\|
\text{ and }
\|u\|+\|A_tu\|$ established above gives the required uniform
equivalence of the graph norms.
\end{proof}

We use interpolation to extend the estimate to the fractional powers $(A+\mathrm iI)^\beta$ and $(A_t+\mathrm iI)^\beta$
for $0<\beta<1$.

\begin{lemma}
\label{lem:fractional-domains}
Suppose that the hypotheses of Lemma~\ref{lem:graph-norm-equivalence} hold. Then for every $0\leq\beta\leq1$ and every $t\in\mathbb R$,
\[
\operatorname{Dom}\bigl((A_t+\mathrm i I)^\beta\bigr)
=
\operatorname{Dom}\bigl((A+\mathrm i I)^\beta\bigr).
\]
Moreover, for every compact interval $J\subset\mathbb R$ there are constants $c_{J,\beta}>0
\text{ and }
C_{J,\beta}>0$ such that
\[
c_{J,\beta}
\|(A+\mathrm i I)^\beta u\|
\leq
\|(A_t+\mathrm i I)^\beta u\|
\leq
C_{J,\beta}
\|(A+\mathrm i I)^\beta u\|
\]
for all $t\in J$ and all $u\in \operatorname{Dom}\bigl((A+\mathrm i I)^\beta\bigr)$.
\end{lemma}

\begin{proof}
The assertion is immediate for $\beta=0$ and follows from Lemma~3 for $\beta=1$.
Let $0<\beta<1$. For a self-adjoint operator $T$, equip $\operatorname{Dom}T$ with the norm
\[
    \|u\|_{T,1}:=\|(T+\mathrm i I)u\|.
\]
We have the standard interpolation identity
\[
    [\mathcal H,\operatorname{Dom}T]_\beta
    =
    \operatorname{Dom}(T+\mathrm i I)^\beta,
\]
and the norm of the interpolation space coincides with the norm
\[
    u\longmapsto \|(T+\mathrm i I)^\beta u\|.
\]
This follows directly from the spectral theorem and the complex interpolation
formula for weighted $L^2$ spaces. Fix a compact interval $J\subset\mathbb R$.
By Lemma~3 there exist constants $c_J,C_J>0$, independent of $t\in J$, such that
\[
    c_J\|(A+\mathrm i I)u\|
    \leq
    \|(A_t+\mathrm i I)u\|
    \leq
    C_J\|(A+\mathrm i I)u\|,
    \qquad u\in\operatorname{Dom}A.
\]
Thus the identity map
\[
    \operatorname{id}\colon
    \operatorname{Dom}A\longrightarrow\operatorname{Dom}A_t
\]
has norm at most $C_J$, and its inverse has norm at most $c_J^{-1}$.
On $\mathcal H$ both maps have norm $1$. By exactness of the complex interpolation functor,
\[
    \|\operatorname{id}\colon
    [\mathcal H,\operatorname{Dom}A]_\beta
    \longrightarrow
    [\mathcal H,\operatorname{Dom}A_t]_\beta\|
    \leq C_J^\beta,
\]
and
\[
    \|\operatorname{id}\colon
    [\mathcal H,\operatorname{Dom}A_t]_\beta
    \longrightarrow
    [\mathcal H,\operatorname{Dom}A]_\beta\|
    \leq c_J^{-\beta}.
\]
The interpolation identity now gives
\[
    \operatorname{Dom}(A_t+\mathrm i I)^\beta
    =
    \operatorname{Dom}(A+\mathrm i I)^\beta
\]
and
\[
    c_J^\beta\|(A+\mathrm i I)^\beta u\|
    \leq
    \|(A_t+\mathrm i I)^\beta u\|
    \leq
    C_J^\beta\|(A+\mathrm i I)^\beta u\|
\]
for all $t\in J$ and $u\in\operatorname{Dom}(A+\mathrm i I)^\beta$. Thus the constants in the statement of the lemma can be taken to be
\[
    c_{J,\beta}=c_J^\beta,
    \qquad
    C_{J,\beta}=C_J^\beta.
\]
\end{proof}

By Lemma~4, the operators $(A+\mathrm iI)^\alpha$ and $(A_t+\mathrm iI)^\alpha$ have the same domain, with equivalent norms.
We now show that condition $K(A+\mathrm iI)^{-\alpha}\in\boldsymbol S_p$ is therefore preserved when $A$ is replaced by $A_t$.

\begin{lemma}
Let $A$ and $B$ be self-adjoint operators and let $\gamma>0$. Suppose that
\[
  \operatorname{Dom}(A+\mathrm iI)^\gamma
  =\operatorname{Dom}(B+\mathrm iI)^\gamma
\]
and that the norms $\|(A+\mathrm iI)^\gamma u\|$ and $\|(B+\mathrm iI)^\gamma u\|$ are equivalent on this domain.
Let $X$ be a linear operator in $\mathcal H$ such that
\[
  \operatorname{Dom}\bigl((A+\mathrm iI)^\gamma\bigr)
  \subseteq \operatorname{Dom}X.
\]
Then
\[
  X(B+\mathrm iI)^{-\gamma}
  =X(A+\mathrm iI)^{-\gamma}
   \bigl[(A+\mathrm iI)^\gamma(B+\mathrm iI)^{-\gamma}\bigr],
\]
where the operator in square brackets is bounded.
In particular, if $X(A+\mathrm iI)^{-\gamma}\in\boldsymbol S_p$ for some $0<p<\infty$, then $X(B+\mathrm iI)^{-\gamma}\in\boldsymbol S_p$.
\end{lemma}

\begin{proof}
For $v\in\mathcal H$ put $u=(B+\mathrm iI)^{-\gamma}v$. By hypothesis, $u\in\operatorname{Dom}(A+\mathrm iI)^\gamma$, and the equivalence of the norms gives
\[
  \|(A+\mathrm iI)^\gamma u\|
  \leq C\|(B+\mathrm iI)^\gamma u\|=C\|v\|.
\]
Thus the operator in square brackets is bounded.
The factorization follows from the identity $u=(A+\mathrm iI)^{-\gamma}(A+\mathrm iI)^\gamma u$.
If the first factor belongs to $\boldsymbol S_p$, the product belongs to $\boldsymbol S_p$.
The same argument applies to any operator ideal, in particular to the class of compact operators.
\end{proof}

\begin{proof}[Proof of Theorem~1]
Since $0<p<\infty$, every operator of class $\boldsymbol S_p$ is compact. In particular, $K(A+\mathrm i I)^{-1}$ is compact.
By Lemma~2, $K$ is infinitesimally $A$-bounded. By Lemma~3, each $A_t=A+tK$
is self-adjoint on $\operatorname{Dom}A$, and the graph norms of $A$ and $A_t$ are locally
uniformly equivalent in $t$. By Lemma~4, for each $0\leq\alpha\leq1$ we have $\operatorname{Dom}\bigl((A_t+\mathrm i I)^\alpha\bigr)
=
\operatorname{Dom}\bigl((A+\mathrm i I)^\alpha\bigr)$
with equivalent norms. Applying Lemma~5 with $B=A_t$, $X=K$ and $\gamma=\alpha$, we obtain
\[
K(A_t+\mathrm i I)^{-\alpha}
\in\boldsymbol S_p
\]
and the factorization
\[
K(A_t+\mathrm i I)^{-\alpha}
=
K(A+\mathrm i I)^{-\alpha}
(A+\mathrm i I)^\alpha
(A_t+\mathrm i I)^{-\alpha}.
\]
Finally, if $J\subset\mathbb R$ is compact, Lemma~4 gives
\[
\sup_{t\in J}
\bigl\|
(A+\mathrm i I)^\alpha
(A_t+\mathrm i I)^{-\alpha}
\bigr\|
<\infty.
\]
Hence
\[
\bigl\|
K(A_t+\mathrm i I)^{-\alpha}
\bigr\|_{\boldsymbol S_p}
\leq
\bigl\|
K(A+\mathrm i I)^{-\alpha}
\bigr\|_{\boldsymbol S_p}
\bigl\|
(A+\mathrm i I)^\alpha
(A_t+\mathrm i I)^{-\alpha}
\bigr\|,
\]
and the family is locally uniformly bounded in $\boldsymbol S_p$.
\end{proof}

The following corollary shows that in the condition
$K(A_s+\mathrm iI)^{-\alpha}\in\boldsymbol S_p$ the initial parameter $s\in\mathbb R$ can be chosen arbitrarily.

\begin{corollary}
\label{cor:base-point-invariance}
Under the hypotheses of Theorem~1, for all $s,t\in\mathbb R$ we have
\[
K(A_s+\mathrm i I)^{-\alpha}
\in\boldsymbol S_p
\Longleftrightarrow
K(A_t+\mathrm i I)^{-\alpha}
\in\boldsymbol S_p.
\]
\end{corollary}

\begin{proof}
By Theorem~1, the operators $A_r$, $r\in\mathbb R$, are self-adjoint on the common domain
$\operatorname{Dom}A$, and the spaces $\operatorname{Dom}\bigl((A_r+\mathrm i I)^\alpha\bigr)$ coincide with equivalent norms.
Applying Lemma~5 to the pair $A_s,A_t$ and the operator $X=K$ gives the required
factorization and the forward implication. Interchanging $s$ and $t$
gives the reverse implication.
\end{proof}

For compactness to be preserved along the path $A_t=A+tK$, it suffices to assume that $K(A+\mathrm iI)^{-\alpha}$ is compact.

\begin{corollary}
\label{cor:compact-stability}
Let $0<\alpha\leq1$, let $A$ and $K$ be self-adjoint, and suppose that $\operatorname{Dom}|A|^\alpha\subset\operatorname{Dom}K$.
If $K(A+\mathrm iI)^{-\alpha}$ is compact, then for every $t\in\mathbb R$ the operator $A_t=A+tK$ is self-adjoint on $\operatorname{Dom}A$
and the operator $K(A_t+\mathrm iI)^{-\alpha}$ is compact.
\end{corollary}

\begin{proof}
Since $\alpha\leq1$, in the identity
\[
  K(A+\mathrm iI)^{-1}
  =K(A+\mathrm iI)^{-\alpha}(A+\mathrm iI)^{\alpha-1}
\]
the first factor on the right is compact and the second is bounded.
It follows that $K(A+\mathrm iI)^{-1}$ is compact. By Lemmas~2 and~3, $A_t$ is self-adjoint on $\operatorname{Dom}A$.
Moreover,
\[
  K(A_t+\mathrm iI)^{-\alpha}
  =K(A+\mathrm iI)^{-\alpha}
   \bigl[(A+\mathrm iI)^\alpha(A_t+\mathrm iI)^{-\alpha}\bigr].
\]
The operator in square brackets is bounded by Lemma~4. Hence $K(A_t+\mathrm iI)^{-\alpha}$ is compact.
\end{proof}

The restriction $\alpha\leq1$ is essential even for the self-adjointness of $A+tK$ on $\operatorname{Dom}A$.
The following example shows that for $\alpha>1$ even the condition $K(A+\mathrm iI)^{-\alpha}\in\boldsymbol S_p$ does not
guarantee self-adjointness on this domain.

\begin{example}
Let $\alpha>1$ and $0<p<\infty$. Consider the Hilbert space $\mathcal H=\ell^2(\mathbb N)$. Choose $r>0$ such that
$$r p(\alpha-1)>1.$$
Define the operator $A$ by
\[
Ae_n=n^r e_n,
\;n\geq1,
\]
on the domain
\[
\operatorname{Dom}A
=
\left\{
x=(x_n)_{n\geq1}\in\ell^2:
\sum_{n\geq1}n^{2r}|x_n|^2<\infty
\right\}.
\]
The operator $A$ is positive, unbounded and self-adjoint. Fix $t_0\in(0,1)$ and put
\[
K:=-t_0^{-1}A,
\;
\operatorname{Dom}K=\operatorname{Dom}A.
\]
Then $K$ is self-adjoint. Moreover, since $\alpha>1$,
\[
\operatorname{Dom}|A|^\alpha
\subset
\operatorname{Dom}A
=
\operatorname{Dom}K,
\]
so the product $K(A+\mathrm i I)^{-\alpha}$ is well defined. On the standard basis we have
\[
K(A+\mathrm i I)^{-\alpha}e_n
=
-t_0^{-1}
n^r(n^r+\mathrm i)^{-\alpha}e_n.
\]
Hence the singular values of this operator satisfy
\[
s_n\bigl(K(A+\mathrm i I)^{-\alpha}\bigr)
\asymp
n^{-r(\alpha-1)}.
\]
By the choice of $r$,
\[
\sum_{n\geq1}
s_n\bigl(K(A+\mathrm i I)^{-\alpha}\bigr)^p
<\infty.
\]
Thus
\[
K(A+\mathrm i I)^{-\alpha}
\in\boldsymbol S_p.
\]
On the other hand,
\[
A+t_0K
=
A-t_0t_0^{-1}A
=
0
\]
on $\operatorname{Dom}A$. Since $A$ is unbounded, $\operatorname{Dom}A$ is a dense proper subspace of $\mathcal H$
and is not closed in the norm of $\mathcal H$. The zero operator with domain $\operatorname{Dom}A$ is
therefore not closed and hence is not self-adjoint. This proves the assertion.
\end{example}

This example shows that the restriction $0<\alpha\leq1$ in Theorem~1 is essential in the
absence of further assumptions on $A$ and $K$. Lemma~5 remains valid for every
$\gamma>0$. Thus, for $\gamma>1$, the conclusion $K(A_t+\mathrm i I)^{-\gamma}
\in\boldsymbol S_p$ can be obtained under the additional assumption that
$$\operatorname{Dom}\bigl((A_t+\mathrm i I)^\gamma\bigr)
=\operatorname{Dom}\bigl((A+\mathrm i I)^\gamma\bigr)$$
with equivalent norms.

\section{Regularity of $\alpha$-relative perturbations of class $\boldsymbol S_p$}
\label{sec:continuity}

Throughout this section $\alpha$ is fixed. By Theorem~1, condition $K(A+\mathrm iI)^{-\alpha}\in\boldsymbol S_p$ implies that
\[
  C(t):=K(A_t+\mathrm iI)^{-\alpha}\in\boldsymbol S_p
  \;\;\; \forall t\in\mathbb R.
\]
We now study the dependence of $C(t)$ on $t$ in $\boldsymbol S_p$. The case $p=1$ is
particularly important for the trace formula. The estimate for the derivative
of the trace of $f(A_t)-f(A)$ involves the trace norm of $C(t)$, which is then integrated
with respect to $t$ from zero to one.

The following theorem establishes local Lipschitz continuity and differentiability of $t\mapsto C(t)$
in $\boldsymbol S_p$ for $0<p<\infty$ and gives a formula for the derivative.
\begin{theorem}
Assume the hypotheses of Theorem~1 and let $A_t$ be as above. Then the map
\[
  t\longmapsto K(A_t+\mathrm iI)^{-\alpha},
  \;\;\; t\in\mathbb R,
\]
is locally Lipschitz on $\mathbb R$ and everywhere differentiable as a map into $\boldsymbol S_p$.
Both properties are understood in the $\boldsymbol S_p$ norm for $1\leq p<\infty$ and in
the $\boldsymbol S_p$ quasi-norm for $0<p<1$.
\end{theorem}

For $t\in\mathbb R$ put $L_t:=I-\mathrm i A_t$. Then $A_t+\mathrm i I=\mathrm i L_t$. With a consistent choice of branches for the fractional powers,
\[(A_t+\mathrm i I)^{-\alpha}
=\mathrm i^{-\alpha}L_t^{-\alpha}.\]
The operator $L_t$ is normal and its spectrum is given by $\sigma(L_t)
=
\{1-\mathrm i x:x\in\sigma(A_t)\}$.
In particular, $\operatorname{Re}z=1
$ for all $z\in\sigma(L_t)$. For $\lambda\geq0$ put
\[
R_t(\lambda)
:=
(L_t+\lambda I)^{-1}.
\]
For $s,t\in\mathbb R$ let
\[
  Q(s,t)=L_s^\alpha L_t^{-\alpha}
        =(A_s+\mathrm iI)^\alpha(A_t+\mathrm iI)^{-\alpha}.
\]
By Lemma~4, $Q(s,t)$ is bounded. The definition of $C(t)$ gives
\[
  C(t)-C(s)=C(s)\bigl(Q(s,t)-I\bigr).
\]
Thus, to prove Theorem~2, it suffices to bound $\|Q(s,t)-I\|$ by a constant times $|t-s|$ on
each compact interval and, for fixed $s$, to find the derivative of $Q(s,t)$
with respect to $t$ at $t=s$ in the operator norm. We begin with an estimate for $\|L_t^\alpha R_t(\lambda)\|$.

\begin{lemma}
\label{lem:spectral-resolvent-estimate}
Let $0<\alpha\leq1$. Then for all $t\in\mathbb R$ and $\lambda\geq0$,
\begin{equation}
\bigl\|
L_t^\alpha R_t(\lambda)
\bigr\|
\leq
(1+\lambda)^{\alpha-1}.
\label{eq:spectral-resolvent-estimate}
\end{equation}
\end{lemma}

\begin{proof}
By the spectral theorem for the normal operator $L_t$,
\[
\bigl\|
L_t^\alpha R_t(\lambda)
\bigr\|
=
\sup_{x\in\sigma(A_t)}
\frac{|1-\mathrm i x|^\alpha}
{|1+\lambda-\mathrm i x|}.
\]

Fix $x\in\mathbb R$ and put $z=1-\mathrm i x$. Then $|z| = (1+x^2)^{1/2}$ and
\[
|z+\lambda|
=
\bigl((1+\lambda)^2+x^2\bigr)^{1/2}.
\]
It follows that
\[
|z|\leq|z+\lambda|
\]
and
\[
|z+\lambda|\geq1+\lambda.
\]
Hence
$$\frac{|z|^\alpha}{|z+\lambda|}
=
\left(
\frac{|z|}{|z+\lambda|}
\right)^\alpha
|z+\lambda|^{\alpha-1}
\leq
|z+\lambda|^{\alpha-1}.$$
Since $\alpha-1\leq0$ and $|z+\lambda|\geq1+\lambda$, we have $|z+\lambda|^{\alpha-1}
\leq
(1+\lambda)^{\alpha-1}$.
Taking the supremum over $x\in\sigma(A_t)$ gives~\eqref{eq:spectral-resolvent-estimate}.
\end{proof}

In Lemma~6 the two factors correspond to the same value of $t$.
We shall need estimates for $L_s^\alpha R_t(\lambda)$ and $K R_s(\lambda)$. For this purpose we use the uniform
bounds from the preceding section.

\begin{lemma}
For every compact interval $J\subset\mathbb R$ we have
\[
  \sup_{s,t\in J}\|Q(s,t)\|<\infty,
  \qquad
  \sup_{t\in J}\|K L_t^{-\alpha}\|_{\boldsymbol S_p}<\infty.
\]
\end{lemma}

\begin{proof}
By Lemma~4, the norms $u\mapsto\|(A_t+\mathrm iI)^\alpha u\|$ on the common domain of the fractional powers
are uniformly equivalent for $t\in J$. Hence there exists $c>0$ such that
\[
  \|(A_s+\mathrm iI)^\alpha u\|
  \leq c\,\|(A_t+\mathrm iI)^\alpha u\|,
  \qquad s,t\in J.
\]
Taking $u=(A_t+\mathrm iI)^{-\alpha}v$ gives $\|Q(s,t)v\|\leq c\|v\|$. This proves the first assertion.
The second follows from Theorem~1 and the equality $\|K L_t^{-\alpha}\|_{\boldsymbol S_p}
 =\|C(t)\|_{\boldsymbol S_p}$.
\end{proof}
Lemmas~6 and~7 give the following two estimates.
\begin{corollary}
For every compact interval $J\subset\mathbb R$ there exists $M>0$ such that for all $s,t\in J$ and $\lambda\geq0$,
\[
  \|L_s^\alpha R_t(\lambda)\|\leq M(1+\lambda)^{\alpha-1},
  \qquad
  \|K R_s(\lambda)\|\leq M(1+\lambda)^{\alpha-1}.
\]
\end{corollary}

\begin{proof}
Write the two products as
\[
  L_s^\alpha R_t(\lambda)=Q(s,t)L_t^\alpha R_t(\lambda),
  \qquad
  K R_s(\lambda)=(K L_s^{-\alpha})L_s^\alpha R_s(\lambda).
\]
By Lemma~7, the first factors on the right are uniformly bounded in the
operator norm for $s,t\in J$, since $\|T\|\leq\|T\|_{\boldsymbol S_p}$ for $T\in\boldsymbol S_p$.
Apply Lemma~6 to the second factors.
\end{proof}

For $0<\alpha<1$ we express $Q(s,t)-I$ using the integral representation of a fractional
power. The estimates in Corollary~3 allow us to divide this identity by $t-s$
and pass to the limit under the integral sign in the operator norm as $t\to s$.

\begin{lemma}
Let $0<\alpha<1$. Then for all $s,t\in\mathbb R$,
\[
  Q(s,t)-I
  =\frac{\mathrm i\sin(\pi\alpha)}{\pi}(t-s)
    \int_0^\infty \lambda^{-\alpha}
    L_s^\alpha R_t(\lambda)K R_s(\lambda)\,d\lambda,
\]
where the integral converges in the operator norm. For every compact
interval $J\subset\mathbb R$ there exists $C>0$ such that
\[
  \|Q(s,t)-I\|\leq C|t-s|, \qquad s,t\in J.
\]
For each fixed $s\in\mathbb R$, the map $t\mapsto Q(s,t)$ is differentiable at $t=s$ in the operator norm, and
\[
  \left.\frac{d}{dt}Q(s,t)\right|_{t=s}
  =\frac{\mathrm i\sin(\pi\alpha)}{\pi}
    \int_0^\infty \lambda^{-\alpha}
    L_s^\alpha R_s(\lambda)K R_s(\lambda)\,d\lambda.
\]
\end{lemma}

\begin{proof}
Put $c=\sin(\pi\alpha)/\pi$. By the spectral theorem and the integral representation of $z^{-\alpha}$ in
the right half-plane,
\[
  L_t^{-\alpha}
  =c\int_0^\infty \lambda^{-\alpha}R_t(\lambda)\,d\lambda.
\]
The integral converges in the operator norm since $\|R_t(\lambda)\|\leq(1+\lambda)^{-1}$.
The identity $L_s-L_t=\mathrm i(t-s)K$ and the second resolvent identity give
\[
  R_t(\lambda)-R_s(\lambda)
  =\mathrm i(t-s)R_t(\lambda)K R_s(\lambda).
\]

We justify applying $L_s^\alpha$ under the integral sign. For $0<\varepsilon<b<\infty$ put
\[
  X(\varepsilon,b)
  =c\int_\varepsilon^b \lambda^{-\alpha}
    \bigl(R_t(\lambda)-R_s(\lambda)\bigr)\,d\lambda.
\]
As $\varepsilon\downarrow0$ and $b\uparrow\infty$, the operator $X(\varepsilon,b)$ converges in the operator norm to $L_t^{-\alpha}-L_s^{-\alpha}$.
The range of $R_t(\lambda)-R_s(\lambda)$ is contained in $\operatorname{Dom}A\subset\operatorname{Dom}L_s^\alpha$. By the resolvent identity, both the
difference of the resolvents and its product on the left by $L_s^\alpha$ are continuous
in $\lambda$ in the operator norm on $[\varepsilon,b]$. Since $L_s^\alpha$ is closed, it follows that
\[
  L_s^\alpha X(\varepsilon,b)
  =\mathrm ic(t-s)\int_\varepsilon^b \lambda^{-\alpha}
    L_s^\alpha R_t(\lambda)K R_s(\lambda)\,d\lambda.
\]

Choose a compact interval $J$ containing $s$ and $t$.
If $M$ is the constant in Corollary~3 for this interval, then
\[
  \lambda^{-\alpha}\|L_s^\alpha R_t(\lambda)K R_s(\lambda)\|
  \leq M^2\lambda^{-\alpha}(1+\lambda)^{2\alpha-2}.
\]
The majorant is integrable on $(0,\infty)$, since it is of order $\lambda^{-\alpha}$ at zero
and of order $\lambda^{\alpha-2}$ at infinity. Hence the integral converges in the operator norm.
Passing to the limit and using once more the fact that $L_s^\alpha$ is closed gives
the stated representation for
\[
  L_s^\alpha(L_t^{-\alpha}-L_s^{-\alpha})=Q(s,t)-I.
\]
Since the same majorant works for all $s,t\in J$, this representation gives $\|Q(s,t)-I\|\leq C|t-s|$.

It remains to compute the derivative. Fix $s$ and divide the integral
representation of $Q(s,t)-I$ by $t-s$. For each $\lambda>0$ the resolvent identity gives
\[
  \|L_s^\alpha(R_t(\lambda)-R_s(\lambda))\|
  \leq |t-s|\,\|L_s^\alpha R_t(\lambda)\|\,\|K R_s(\lambda)\|.
\]
By Corollary~3, the right-hand side tends to zero as $t\to s$. Thus the integrand
converges in the operator norm to $\lambda^{-\alpha}L_s^\alpha R_s(\lambda)K R_s(\lambda)$. The integrable majorant obtained above
allows us to pass to the limit under the integral sign. This gives the formula
for the derivative.
\end{proof}

For $\alpha=1$ the operator $(A_t+\mathrm iI)^{-\alpha}$ is the resolvent. In this case the difference $Q(s,t)-I$
can be expressed directly in terms of $C(t)=K(A_t+\mathrm iI)^{-1}$.

\begin{lemma}
Let $\alpha=1$. Then for all $s,t\in\mathbb R$,
\[
  Q(s,t)-I=-(t-s)C(t).
\]
In particular, for every compact interval $J\subset\mathbb R$ there exists $M>0$ such that
\[
  \|Q(s,t)-I\|\leq M|t-s|, \qquad s,t\in J.
\]
For each fixed $s\in\mathbb R$, the map $t\mapsto Q(s,t)$ is differentiable at $t=s$ in the operator norm, and
\[
  \left.\frac{d}{dt}Q(s,t)\right|_{t=s}=-C(s).
\]
\end{lemma}

\begin{proof}
The identity $A_s=A_t-(t-s)K$ gives
\[
  Q(s,t)
  =(A_s+\mathrm iI)(A_t+\mathrm iI)^{-1}
  =I-(t-s)K(A_t+\mathrm iI)^{-1}
  =I-(t-s)C(t).
\]
By Theorem~1, $\|C(t)\|$ is bounded on every compact interval $J$.
Thus the estimate for $Q(s,t)-I$ holds with $M=\sup_{r\in J}\|C(r)\|$.

Fix $s$. The identity $C(t)=C(s)Q(s,t)$ implies that
\[
  \|C(t)-C(s)\|\leq\|C(s)\|\,\|Q(s,t)-I\|
  \longrightarrow 0 \qquad (t\to s).
\]
Consequently,
\[
  \frac{Q(s,t)-I}{t-s}=-C(t)\longrightarrow -C(s)
  \qquad (t\to s)
\]
in the operator norm.
\end{proof}

Lemmas~8 and~9 give an estimate for $Q(s,t)-I$ and a formula for the derivative of
$Q(s,t)$ with respect to $t$ at $t=s$. To apply these results to $C(t)$, we use the
identity $C(t)=C(s)Q(s,t)$.

\begin{proof}[Proof of Theorem~2]
Subtracting $C(s)$ from both sides of this identity, we obtain
\[
  C(t)-C(s)=C(s)\bigl(Q(s,t)-I\bigr).
\]
Fix a compact interval $J\subset\mathbb R$. By Lemma~8 for $0<\alpha<1$ and Lemma~9 for $\alpha=1$,
there exists $M>0$ such that
\[
  \|Q(s,t)-I\|\leq M|t-s|, \qquad s,t\in J.
\]
Hence
\[
  \|C(t)-C(s)\|_{\boldsymbol S_p}
  \leq M\sup_{r\in J}\|C(r)\|_{\boldsymbol S_p}\,|t-s|.
\]
The supremum is finite by Theorem~1. This proves the local Lipschitz continuity of
$t\mapsto C(t)$ in $\boldsymbol S_p$.

We now prove differentiability. Fix $s\in\mathbb R$. For $t\ne s$ we have
\[
  \frac{C(t)-C(s)}{t-s}
  =C(s)\frac{Q(s,t)-I}{t-s}.
\]
By Lemmas~8 and~9, the second factor on the right converges in the operator
norm as $t\to s$. For any bounded operator $X$ we have
\[
  \|C(s)X\|_{\boldsymbol S_p}
  \leq \|C(s)\|_{\boldsymbol S_p}\,\|X\|.
\]
This estimate also holds for $0<p<1$. Thus the difference quotient on the left
converges in $\boldsymbol S_p$ and
\[
  C'(s)=C(s)\left.\frac{d}{dt}Q(s,t)\right|_{t=s}.
\]

\emph{The case $0<\alpha<1$.}
Substituting the expression for the derivative from Lemma~8, we obtain
\[
  C'(s)
  =\frac{\mathrm i\sin(\pi\alpha)}{\pi}\,C(s)
    \int_0^\infty \lambda^{-\alpha}
    L_s^\alpha R_s(\lambda)\,K R_s(\lambda)\,d\lambda.
\]
The integral converges in the operator norm.

\emph{The case $\alpha=1$.}
By Lemma~9, the derivative of $Q(s,t)$ with respect to $t$ at $t=s$ is $-C(s)$. Hence
\[
  C'(s)=-C(s)^2.
\]
\end{proof}
In their proof of the trace formula, Aleksandrov and Peller showed that, if $K(A+\mathrm iI)^{-1}\in\boldsymbol S_1$,
the map $t\mapsto K(A_t+\mathrm iI)^{-1}$ is continuous on $[0,1]$ in the trace norm~\cite{AP25}. For $\alpha=p=1$,
Theorem~2 also gives differentiability of this map in the trace norm.

\section{The weighted trace formula}

In this section we consider the case $p=1$ and $0<\alpha<1$.
Under the assumption that $K\langle A\rangle^{-\alpha}\in\boldsymbol S_1$,
we obtain a formula for the trace of $f(A+K)-f(A)$ and show that the
spectral shift function is integrable with respect to the weight
$\langle x\rangle^{-\alpha}$.

We call a pair $(A,K)$ of self-adjoint operators \textit{admissible} if
\[
  \operatorname{Dom}\langle A\rangle^\alpha
  \subset \operatorname{Dom}K,
  \;\;\;
  K\langle A\rangle^{-\alpha}\in\boldsymbol S_1.
\]
For an everywhere differentiable function $f\colon\mathbb R\to\mathbb C$, set
\[
  (\Theta_\alpha f)(x,y)
  =\langle x\rangle^{\alpha/2}
   (\mathfrak D f)(x,y)
   \langle y\rangle^{\alpha/2},
\]
where $(\mathfrak Df)(x,y)=(f(x)-f(y))/(x-y)$ for $x\ne y$
and $(\mathfrak Df)(x,x)=f'(x)$.
We denote by $\|\cdot\|_{\mathfrak M}$ the norm of a universal Schur
multiplier on $\mathbb R^2$.
The diagonal values are given by $(\mathfrak D f)(x,x)=f'(x)$.
Let $\mathrm{ROL}_\alpha$ denote the class of all such functions $f$
for which $\Theta_\alpha f$ is a Schur multiplier with respect to every
pair of Borel spectral measures on $\mathbb R$.

\begin{theorem}
Let $0<\alpha<1$, let $(A,K)$ be an admissible pair, and let $B=A+K$.
For every $f\in\mathrm{ROL}_\alpha$, the difference $f(B)-f(A)$
extends to a trace class operator. There exists a unique real-valued
function $\xi_{B,A}\in L^1(\mathbb R,\langle x\rangle^{-\alpha}\,dx)$
such that
\begin{equation*}
  \operatorname{Tr}\bigl(f(B)-f(A)\bigr)
  =\int_{\mathbb R} f'(x)\,\xi_{B,A}(x)\,dx
  \;\;\;  \forall f\in\mathrm{ROL}_\alpha.
\end{equation*}
The integral converges absolutely.
\end{theorem}

For $0\leq t\leq1$, put $W_t=\langle A_t\rangle^\alpha$
and let $E_t$ be the spectral measure of $A_t$.
The following representation of $f(A_s)-f(A_t)$ will allow us
to pass to the limit in the difference quotient.

\begin{lemma}
Let $(A,K)$ be an admissible pair. For every $s,t\in[0,1]$,
there exists a unique bounded operator $H(s,t)$ such that
\[
  H(s,t)u=W_s^{-1/2}K W_t^{-1/2}u,
  \qquad u\in\operatorname{Dom}W_t^{1/2}.
\]
The operator $H(s,t)$ belongs to $\boldsymbol S_1$ and depends
continuously on $(s,t)$ in the trace norm.
For every $f\in\mathrm{ROL}_\alpha$, the difference $f(A_s)-f(A_t)$
extends to a trace class operator, and
\begin{equation*}
  f(A_s)-f(A_t)
  =(s-t)\iint_{\mathbb R^2}
    (\Theta_\alpha f)(x,y)\,dE_s(x)\,H(s,t)\,dE_t(y).
\end{equation*}
Put $H_t=H(t,t)$. Then $H_t$ is self-adjoint and
\begin{equation*}
  \|H_t\|_{\boldsymbol S_1}
  \leq \|K W_t^{-1}\|_{\boldsymbol S_1}.
\end{equation*}
\end{lemma}

\begin{proof}
We first verify that the product defining $H(s,t)$ is well defined.
By Lemma~4,
\[
  \operatorname{Dom}W_t=\operatorname{Dom}W_0
  \subseteq\operatorname{Dom}K.
\]
If $u\in\operatorname{Dom}W_t^{1/2}$, then
$W_t^{-1/2}u\in\operatorname{Dom}W_t$, so we can apply $K$ to this
vector. Since $\operatorname{Dom}W_t^{1/2}$ is dense, a bounded
extension, if it exists, is unique.

We begin with the case $s=t$. We show that if $W\geq I$,
$\operatorname{Dom}W\subseteq\operatorname{Dom}K$, and
$KW^{-1}\in\boldsymbol S_1$, then $W^{-1/2}KW^{-1/2}$ has
a self-adjoint trace class extension whose trace norm does not exceed
$\|KW^{-1}\|_{\boldsymbol S_1}$.

Put $P_n=E_W([1,n])$ and $K_n=P_nKP_n$. Then
\[
  K_nW^{-1}=P_n(KW^{-1})P_n
  \longrightarrow KW^{-1}
  \quad\text{in }\boldsymbol S_1.
\]
We apply the three-lines theorem to the function
\[
  z\longmapsto W^{-z}K_nW^{z-1},
  \qquad 0\leq\operatorname{Re}z\leq1.
\]
On the two boundary lines of the strip its trace norm is
$\|K_nW^{-1}\|_{\boldsymbol S_1}$ and
$\|W^{-1}K_n\|_{\boldsymbol S_1}$, respectively.
These norms are equal since $K_n$ is self-adjoint. Hence
\[
  \|W^{-1/2}K_nW^{-1/2}\|_{\boldsymbol S_1}
  \leq \|K_nW^{-1}\|_{\boldsymbol S_1}.
\]
The same estimate for $K_n-K_m$ shows that $W^{-1/2}K_nW^{-1/2}$
converges in the trace norm. On $\operatorname{Dom}W^{1/2}$ the limit
agrees with $W^{-1/2}KW^{-1/2}$, since $K_nv\to Kv$ for every
$v\in\operatorname{Dom}W$. Passing to the limit in the last
inequality gives the desired estimate.

In particular, taking $W=W_0$ gives the operator $H(0,0)$.
To construct $H(s,t)$, put
\[
  V_t=\bigl(W_0^{1/2}W_t^{-1/2}\bigr)^*.
\]
By Lemma~4, the operators $W_0^{1/2}W_t^{-1/2}$ are uniformly
bounded for $t\in[0,1]$. On $\operatorname{Dom}W_0^{1/2}$, the
operator $V_t$ is given by $V_tu=W_t^{-1/2}W_0^{1/2}u$.

By the second resolvent identity, $(A_t+\mathrm iI)^{-1}$ depends
continuously on $t$ in the operator norm. Since the function
$x\mapsto\langle x\rangle^{-\alpha/2}$ is continuous and vanishes
at infinity, $W_t^{-1/2}$ is also norm continuous in $t$.
It follows that $V_t$ is strongly continuous on
$\operatorname{Dom}W_0^{1/2}$ and hence, by uniform boundedness,
on the whole space.

Now put
\[
  H(s,t)=V_sH(0,0)V_t^*.
\]
We verify that this is the desired operator. If
$u\in\operatorname{Dom}W_t^{1/2}$, then
$W_t^{-1/2}u\in\operatorname{Dom}W_0$. Thus the definition of
$H(0,0)$ gives
\[
  H(0,0)V_t^*u=W_0^{-1/2}K W_t^{-1/2}u.
\]
Applying $V_s$ to both sides gives
$H(s,t)u=W_s^{-1/2}K W_t^{-1/2}u$.

Since $H(0,0)\in\boldsymbol S_1$, the operator $H(s,t)$ is of trace
class. The strong continuity of $V_s$ and $V_t$ implies that
$V_sH(0,0)V_t^*$ is continuous in the trace norm. For finite rank
operators this follows by writing them as sums of rank one operators,
and the general case follows by approximation in $\boldsymbol S_1$.
Finally, $W_0W_t^{-1}$ is bounded by Lemma~4, and so
\[
  KW_t^{-1}=(KW_0^{-1})(W_0W_t^{-1})\in\boldsymbol S_1.
\]
Applying the estimate proved above with $W=W_t$, we obtain
the self-adjointness of $H_t$ and the estimate for its trace norm.

It remains to prove the formula for the difference. Fix $s,t$ and put
$P=E_s([-n,n])$ and $Q=E_t([-n,n])$. The restrictions of $A_s$ and
$A_t$ to the corresponding spectral subspaces are bounded. We apply
the Birman--Solomyak formula for quasicommutators to these restrictions
and the operator $PQ$ (see~\cite{AP16}). Since
\[
  A_sPQ-PQA_t=(s-t)PKQ
  \qquad\text{on }\operatorname{Dom}A,
\]
we obtain
\[
  f(A_s)PQ-Pf(A_t)Q
  =(s-t)\iint_{\mathbb R^2}
    (\Theta_\alpha f)(x,y)\,dE_s(x)\,
    \bigl(PH(s,t)Q\bigr)\,dE_t(y).
\]
Here the factors $\langle x\rangle^{\alpha/2}$ and
$\langle y\rangle^{\alpha/2}$ in the kernel $\Theta_\alpha f$
cancel the factors $W_s^{-1/2}$ and $W_t^{-1/2}$ in the definition
of $H(s,t)$.

As $n\to\infty$, $PH(s,t)Q$ converges to $H(s,t)$ in the trace
norm. Since $\Theta_\alpha f$ is a Schur multiplier with respect
to $E_s$ and $E_t$, the right-hand side also converges in the trace norm.

For $u\in\operatorname{Dom}f(A_s)\cap\operatorname{Dom}f(A_t)$
and $v\in\operatorname{Dom}(f(A_s)^*)$, the matrix element of the
left-hand side converges to $\bigl((f(A_s)-f(A_t))u,v\bigr)$,
since $P$ and $Q$ converge strongly to $I$. By the growth estimate
for $f$, the common domain of $f(A_s)$ and $f(A_t)$ contains
$\operatorname{Dom}A$ and is therefore dense. Hence the limit of
the right-hand side is the unique bounded extension of
$f(A_s)-f(A_t)$.
\end{proof}

Fix $f\in\mathrm{ROL}_\alpha$ and $t\in[0,1]$. For $s\ne t$, divide
the formula in Lemma~10 by $s-t$. Since $H(s,t)$ converges to $H_t$
in the trace norm as $s\to t$, the estimate for the double operator
integral allows us to replace $H(s,t)$ by $H_t$ with an error tending
to zero in the same norm. The kernel $\Theta_\alpha f$, the operator
$H_t$, and the right spectral measure $E_t$ are now fixed. Only the
left spectral measure $E_s$ depends on $s$.

In the proof of Lemma~10 we showed that $(A_s+\mathrm iI)^{-1}$
converges to $(A_t+\mathrm iI)^{-1}$ in the operator norm as $s\to t$.
The following lemma shows that strong convergence of the resolvents
suffices to pass to the limit in the double operator integral.

\begin{lemma}
Let $\Phi\colon\mathbb R^2\to\mathbb C$ be a bounded function that is
continuous in each variable and is a Schur multiplier with respect to
every pair of Borel spectral measures on $\mathbb R$. Fix a self-adjoint
operator $T$ and a trace class operator $X$. If the self-adjoint operators
$S_n$ and $S$ satisfy
\[
  (S_n+\mathrm iI)^{-1}u \longrightarrow (S+\mathrm iI)^{-1}u\]
  for every $u\in\mathcal H$, then
\[
  \iint_{\mathbb R^2}\Phi(x,y)\,dE_{S_n}(x)\,X\,dE_T(y)
  \longrightarrow
  \iint_{\mathbb R^2}\Phi(x,y)\,dE_S(x)\,X\,dE_T(y)\]
  in the trace norm.
\end{lemma}
\begin{proof}
By the representation of separately continuous Schur multipliers
in~\cite{AP16}, we have
\[
  \Phi(x,y)=\sum_{j\ge1}a_j(x)b_j(y),
  \qquad
  \sup_x\sum_j|a_j(x)|^2\le M,\qquad
  \sup_y\sum_j|b_j(y)|^2\le M,
\]
where $a_j,b_j$ are bounded continuous functions.

First suppose that $Xh=(h,v)u$. With $E_R$ as the left spectral
measure, the double operator integral is $\sum_j a_j(R)Xb_j(T)$.
By the Cauchy--Schwarz inequality, the trace norm of the tail of
this series is at most
\[
  M^{1/2}\|u\|
  \left(\sum_{j>N}\|b_j(T)^*v\|^2\right)^{1/2}.
\]
By the spectral theorem this bound tends to zero as $N\to\infty$,
uniformly in~$R$. For each $j$, the convergence of the resolvents
implies that $a_j(S_n)u\to a_j(S)u$. Thus each finite sum converges
in the trace norm, and the bound on the tail gives the same convergence
for the full series.

By linearity, the result holds for finite rank operators. For an
arbitrary $X\in\boldsymbol S_1$, it follows by approximation in the
trace norm by finite rank operators, since the norms of the double
operator integrals as maps $\boldsymbol S_1\to\boldsymbol S_1$ are
uniformly bounded in~$R$.
\end{proof}
\begin{proof}[Proof of Theorem~3]
Fix $f\in\mathrm{ROL}_\alpha$ and put
\[
  F(t)=f(A_t)-f(A), \qquad 0\leq t\leq1.
\]
By Lemma~10, $F(t)$ is of trace class. The same lemma gives the estimate
\[
  \|F(s)-F(t)\|_{\boldsymbol S_1}
  \leq |s-t|\,\|\Theta_\alpha f\|_{\mathfrak M}
                \|H(s,t)\|_{\boldsymbol S_1}.
\]
Since $H(s,t)$ depends continuously on $(s,t)$ in the trace norm,
the right-hand side is bounded by a constant times $|s-t|$.
Thus the function $t\mapsto\operatorname{Tr}F(t)$ is Lipschitz
on $[0,1]$.

We compute the derivative of $F$ at $t\in(0,1)$. Divide the formula
in Lemma~10 by $s-t$. Replacing $H(s,t)$ by $H_t$ on the right-hand
side introduces an error tending to zero in the trace norm as $s\to t$.
The right spectral measure $E_t$ and the operator $H_t$ are now fixed.
Applying Lemma~11 to the kernel $\Theta_\alpha f$, we obtain
\[
  F'(t)=
  \iint_{\mathbb R^2}(\Theta_\alpha f)(x,y)\,
       dE_t(x)\,H_t\,dE_t(y)
  \qquad\text{in }\boldsymbol S_1.
\]

Only the diagonal values of the kernel enter the trace of this
integral. Put
\[
  g_f(x)=(\Theta_\alpha f)(x,x)
        =\langle x\rangle^\alpha f'(x).
\]
By the formula for the trace of a double operator integral in terms of its diagonal values (see~\cite{Pe16}),
\[
  \frac{d}{dt}\operatorname{Tr}F(t)
  =\operatorname{Tr}\bigl(g_f(A_t)H_t\bigr).
\]
The function $t\mapsto\operatorname{Tr}F(t)$ is absolutely continuous.
Integrating with respect to $t$ and using $F(0)=0$ and $A_1=B$, we obtain
\[
  \operatorname{Tr}\bigl(f(B)-f(A)\bigr)
  =\int_0^1\operatorname{Tr}\bigl(g_f(A_t)H_t\bigr)\,dt.
\]

We construct a single measure for all $f\in\mathrm{ROL}_\alpha$.
For $h\in C_0(\mathbb R)$, set
\[
  \int_{\mathbb R}h(x)\,d\nu(x)
  =\int_0^1\operatorname{Tr}\bigl(h(A_t)H_t\bigr)\,dt.
\]
The right-hand side is well defined since $h(A_t)$ depends continuously
on $t$ in the operator norm and $H_t$ is continuous in
the trace norm. Since $H_t$ is self-adjoint, this formula defines
a finite signed measure $\nu$ satisfying
\[
  \|\nu\|\leq\int_0^1\|H_t\|_{\boldsymbol S_1}\,dt.
\]

We can take $h=g_f$ in the definition of $\nu$. Indeed,
$|g_f(x)|\leq\|\Theta_\alpha f\|_{\mathfrak M}$, and $f'$ is the
pointwise limit of continuous difference quotients. Thus $g_f$ is
the pointwise limit of a uniformly bounded sequence of continuous
functions of compact support. The spectral theorem and the dominated
convergence theorem allow us to pass to the limit in the identity
defining $\nu$. We obtain
\[
  \operatorname{Tr}\bigl(f(B)-f(A)\bigr)
  =\int_{\mathbb R} f'(x)\langle x\rangle^\alpha\,d\nu(x).
\]

We now prove that $\nu$ is absolutely continuous.
The admissibility condition implies that
\[
  K(A+\mathrm iI)^{-1}
  =\bigl(K\langle A\rangle^{-\alpha}\bigr)
   \bigl(\langle A\rangle^\alpha(A+\mathrm iI)^{-1}\bigr)
  \in\boldsymbol S_1,
\]
since the second factor is bounded. By the resolvent identity, the
difference of the resolvents of $A$ and $B$ is of trace class. It
follows from the theorem of Malamud, Neidhardt, and Peller~\cite{MNP19}
that there exists a real-valued function
$\eta\in L^1(\mathbb R,(1+x^2)^{-1}\,dx)$ such that
\[
  \operatorname{Tr}\bigl(\varphi(B)-\varphi(A)\bigr)
  =\int_{\mathbb R}\varphi'(x)\eta(x)\,dx,
  \qquad \varphi\in C_c^\infty(\mathbb R).
\]

To compare the two trace formulas, we verify that
$C_c^\infty(\mathbb R)\subset\mathrm{ROL}_\alpha$.
For $\varphi\in C_c^\infty(\mathbb R)$, put
\[
  a(x)=\frac{\langle x\rangle^{\alpha/2}}{x-\mathrm i},
  \qquad h(x)=(x-\mathrm i)\varphi(x),
  \qquad k(x)=(x-\mathrm i)h(x).
\]
A direct computation gives
\[
  (\Theta_\alpha\varphi)(x,y)
  =a(x)a(y)\bigl((\mathfrak D k)(x,y)-h(x)-h(y)\bigr).
\]
The functions $a$ and $h$ are bounded, and $\mathfrak D k$ is a Schur
multiplier since $k\in C_c^\infty(\mathbb R)$. Thus
$\varphi\in\mathrm{ROL}_\alpha$.

Comparing the trace formulas for $\varphi\in C_c^\infty(\mathbb R)$,
we obtain
\[
  \int_{\mathbb R}\varphi'(x)\langle x\rangle^\alpha\,d\nu(x)
  =\int_{\mathbb R}\varphi'(x)\eta(x)\,dx.
\]
Hence the distribution $\langle x\rangle^\alpha\,d\nu-\eta\,dx$
has zero derivative. It follows that for some real constant $c$,
\[
  \langle x\rangle^\alpha\,d\nu(x)=(\eta(x)+c)\,dx.
\]
Put $\xi_{B,A}=\eta+c$. Then $d\nu(x)=\xi_{B,A}(x)\langle x\rangle^{-\alpha}\,dx$,
and the trace formula takes the desired form
\[
  \operatorname{Tr}\bigl(f(B)-f(A)\bigr)
  =\int_{\mathbb R}f'(x)\xi_{B,A}(x)\,dx,
  \qquad f\in\mathrm{ROL}_\alpha.
\]
The integral converges absolutely since $\langle x\rangle^\alpha f'(x)$
is bounded and $\nu$ is finite.

If two functions in $L^1(\mathbb R,\langle x\rangle^{-\alpha}\,dx)$
satisfy this formula, comparison on $C_c^\infty(\mathbb R)$ shows
that their difference is constant almost everywhere. Since
$\int_{\mathbb R}\langle x\rangle^{-\alpha}\,dx=\infty$,
the constant is zero. This proves uniqueness.

Finally, the estimate for $\nu$ and Lemma~10 give
\begin{equation*}
  \int_{\mathbb R}|\xi_{B,A}(x)|\langle x\rangle^{-\alpha}\,dx
  =\|\nu\|
  \leq\int_0^1\|H_t\|_{\boldsymbol S_1}\,dt
  \leq\int_0^1\|K\langle A_t\rangle^{-\alpha}\|_{\boldsymbol S_1}\,dt.
\end{equation*}
If $K\geq0$, then $H_t\geq0$ for all $t$. In this case $\nu$ is a
positive measure, and hence $\xi_{B,A}\geq0$ almost everywhere and
\[
  \|\nu\|=\nu(\mathbb R)
  =\int_0^1\operatorname{Tr}H_t\,dt
  =\int_0^1\|H_t\|_{\boldsymbol S_1}\,dt.
\]
Thus equality holds in the first inequality above.
\end{proof}

\section{The maximal class of functions for the trace formula}

Let $0<\alpha<1$. By Theorem~3, the trace formula holds for every
$f\in\mathrm{ROL}_\alpha$ and every admissible pair $(A,K)$. We show
that the requirement that $f(A+K)-f(A)$ be of trace class already
characterizes $\mathrm{ROL}_\alpha$. In fact, it suffices to test
this requirement on compact perturbations.

\begin{theorem}
For a continuous function $f\colon\mathbb R\to\mathbb C$, the following
conditions are equivalent.
\begin{enumerate}
\item $f\in\mathrm{ROL}_\alpha$.
\item There exists a constant $L$ such that for all bounded self-adjoint
operators $A$ and $B$,
\[
  \|f(B)-f(A)\|
  \leq L\|(B-A)\langle A\rangle^{-\alpha}\|.
\]
\item For every admissible pair $(A,K)$, the difference
$f(A+K)-f(A)$ extends to a trace class operator.
\item The same assertion holds for every admissible pair $(A,K)$
with $K$ compact.
\end{enumerate}
\end{theorem}
Thus the condition on the weighted divided difference is equivalent
to the estimate in condition~2. Each condition characterizes the functions for
which $f(A+K)-f(A)$ is of trace class for every admissible pair.

We denote the class of functions satisfying condition~2 by
$\mathrm{ROL}_\alpha$. In particular, the theorem asserts that
$\mathrm{ROL}_\alpha=\mathrm{ROL}_\alpha$.

The proof uses the following matrix criterion. For self-adjoint
matrices $A$ and $V$, put
\[
  Df(A)[V]
  =\left.\frac{d}{dh}f(A+hV)\right|_{h=0}.
\]
If $f$ is differentiable at every point of the spectrum of $A$, then
the spectral decomposition $A=\sum_j\lambda_jE_j$ gives
\[
  Df(A)[V]
  =\sum_{j,k}(\mathfrak D f)(\lambda_j,\lambda_k)E_jVE_k.
\]
Indeed, on the finite spectrum in question we may replace $f$ by a
polynomial with the same values and first derivatives. The resulting
error in $f(A+hV)$ is $o(|h|)$.

\begin{lemma}
Let $f$ be everywhere differentiable and let $p=1$ or $p=\infty$.
Suppose that for all self-adjoint matrices $A$ and $V$ we have
\[
  \|Df(A)[V]\|_p
  \leq D\|V\langle A\rangle^{-\alpha}\|_p
\]
with a constant $D$ independent of the size of the matrices.
Here $\|\cdot\|_\infty$ denotes the operator norm.
Then $f\in\mathrm{ROL}_\alpha$ and
\[
  \|\Theta_\alpha f\|_{\mathfrak M}\leq C_\alpha D,
\]
where $C_\alpha$ depends only on $\alpha$.
\end{lemma}

\begin{proof}
Subtracting a constant, we may assume that $f(0)=0$.
For matrices of size one, the hypothesis gives
\[
  |f'(x)|\leq D\langle x\rangle^{-\alpha},
  \qquad
  |f(x)|\leq \frac{D}{1-\alpha}|x|^{1-\alpha}.
\]
Partition the real line into the sets
\[
  \Delta_0=\{x:|x|<2\},\qquad
  \Delta_n=\{x:2^n\leq |x|<2^{n+1}\},\quad n\geq1.
\]
For the restriction of the kernel $\Theta_\alpha f$ to each product
$\Delta_n\times\Delta_m$, we shall prove that
\[
  \|\Theta_\alpha f\|_{\mathfrak M(\Delta_n\times\Delta_m)}
  \leq C_\alpha D\,2^{-\alpha|n-m|/2}.
\]

First suppose that $|n-m|\leq1$. On $\Delta_n\cup\Delta_m$,
the quantity $\langle x\rangle$ is comparable to $2^{\max(n,m)}$.
Thus for matrices $A$ with spectrum in this set,
\[
  \|Df(A)[V]\|_p
  \leq C_\alpha D\,2^{-\alpha\max(n,m)}\|V\|_p.
\]
Take two finite sets of points, one in $\Delta_n$ and the other in
$\Delta_m$, and use them as the diagonal entries of $A$.
For an arbitrary rectangular matrix $X$, apply the last inequality
to the self-adjoint matrix
\[
  V=\begin{pmatrix}0&X\\ X^*&0\end{pmatrix}.
\]
The upper right block of $Df(A)[V]$ is obtained by multiplying each
entry of $X$ by the corresponding value of $\mathfrak D f$. This
bounds the norm of the resulting Schur multiplier. For $p=1$ the same
bound in the operator norm follows by duality. Multiplying the rows
and columns by the corresponding values of $\langle x\rangle^{\alpha/2}$
and $\langle y\rangle^{\alpha/2}$ gives the required bound for
$\Theta_\alpha f$.

Now suppose that $n\geq m+2$. On $\Delta_n\times\Delta_m$ we have
$|y/x|\leq2^{-(n-m-1)}\leq1/2$. Hence
\[
  (\mathfrak D f)(x,y)
  =\sum_{j\geq0}
    \left(\frac{f(x)}{x^{j+1}}\,y^j
          -\frac{1}{x^{j+1}}\,f(y)y^j\right).
\]
After multiplication by the weights, each of the two terms in
parentheses is still a product of a function of $x$ and a function
of $y$. Using the growth estimate for $f$, we obtain
\[
  \|\Theta_\alpha f\|_{\mathfrak M(\Delta_n\times\Delta_m)}
  \leq C_\alpha D
  \left(2^{-\alpha(n-m)/2}
       +2^{-(1-\alpha/2)(n-m)}\right)
  \sum_{j\geq0}2^{-j(n-m-1)}.
\]
Since $0<\alpha<1$, the right-hand side is at most
$C_\alpha D\,2^{-\alpha(n-m)/2}$. The case $m\geq n+2$ follows
by symmetry of the kernel.

It remains to combine these estimates. For fixed $k=n-m$, the
rectangles $\Delta_n\times\Delta_m$ lie in distinct rows and distinct
columns of the block matrix. Hence the norm of Schur multiplication on
this block diagonal is bounded by the supremum of the norms of its
blocks. Summing over $k$, we obtain the same bound for all finite
sets of points,
\[
  C_\alpha D\sum_{k\in\mathbb Z}2^{-\alpha|k|/2}<\infty.
\]
The kernel $\Theta_\alpha f$ is continuous in each variable. By the
finite-dimensional criterion for Schur multipliers, the bound just
obtained implies that $\Theta_\alpha f\in\mathfrak M$.
\end{proof}

\begin{proof}[Proof of Theorem~4]
The implication $(1)\Rightarrow(3)$ follows from Lemma~10.
The implication $(3)\Rightarrow(4)$ is immediate.

Suppose that condition~4 holds. For every self-adjoint
$K\in\boldsymbol S_1$, the operator $K$ is compact and satisfies
$K\langle A\rangle^{-\alpha}\in\boldsymbol S_1$. Hence
$f(A+K)-f(A)\in\boldsymbol S_1$ for every self-adjoint trace class
perturbation. By the criterion of Aleksandrov and Peller~\cite{AP16},
$f$ is operator Lipschitz on $\mathbb R$ and is therefore everywhere
differentiable.

We first show that there exists $\varepsilon>0$ with the following
property. For self-adjoint matrices $A$ and $V$ of any size, the
conditions
\[
  \|V\|\leq\varepsilon,\qquad
  \|V\langle A\rangle^{-\alpha}\|_{\boldsymbol S_1}
  \leq\varepsilon
\]
imply that
\[
  \|f(A+V)-f(A)\|_{\boldsymbol S_1}\leq1.
\]
Otherwise, for every $n$ there would be matrices $A_n,V_n$ for which
the first two norms are at most $2^{-n}$ and the last norm is greater
than one. Form the block diagonal operators
\[
  A=\operatorname{diag}(A_1,A_2,\ldots),\qquad
  K=\operatorname{diag}(V_1,V_2,\ldots).
\]
The operator $A$ is self-adjoint on its natural domain. The operator
$K$ is compact since its blocks are finite-dimensional and
$\|V_n\|\to0$. Moreover,
\[
  \|K\langle A\rangle^{-\alpha}\|_{\boldsymbol S_1}
  =\sum_{n\geq1}
    \|V_n\langle A_n\rangle^{-\alpha}\|_{\boldsymbol S_1}
  <\infty.
\]
Thus condition~4 applies to this pair. However, the compression of
$f(A+K)-f(A)$ to the first $N$ blocks has trace norm
\[
  \sum_{n=1}^{N}\|f(A_n+V_n)-f(A_n)\|_{\boldsymbol S_1}>N.
\]
This is impossible for a trace class operator. Hence such an
$\varepsilon$ exists.

We now use this estimate to bound the derivative. Fix self-adjoint
matrices $A,V$ and put $d=\|V\langle A\rangle^{-\alpha}\|_{\boldsymbol S_1}$.
It suffices to consider the case $d>0$. For a positive integer $m$,
put $h=\varepsilon/(md)$. Form a finite block diagonal matrix with $m$
identical blocks $A$ and perturb each block by $hV$. The operator norm
of this perturbation is $h\|V\|$, and its trace norm after multiplication
by the weight is $mhd=\varepsilon$. Thus for all sufficiently large $m$,
\[
  m\|f(A+hV)-f(A)\|_{\boldsymbol S_1}\leq1.
\]
Since $mh=\varepsilon/d$, letting $m\to\infty$ gives
\[
  \|Df(A)[V]\|_{\boldsymbol S_1}
  \leq \varepsilon^{-1}
       \|V\langle A\rangle^{-\alpha}\|_{\boldsymbol S_1}.
\]
Applying Lemma~12 with $p=1$ proves $(4)\Rightarrow(1)$.

Suppose now that condition~2 holds. Since
$\|\langle A\rangle^{-\alpha}\|\leq1$, the function $f$ is operator
Lipschitz and hence everywhere differentiable. Apply condition~2 to
the matrices $B=A+hV$. Dividing by $|h|$ and passing to the limit,
we obtain
\[
  \|Df(A)[V]\|\leq L\|V\langle A\rangle^{-\alpha}\|.
\]
Lemma~12 with $p=\infty$ gives $(2)\Rightarrow(1)$.

We prove the converse implication. Let $f\in\mathrm{ROL}_\alpha$ and
let $A,B$ be bounded self-adjoint operators. Put
\[
  K=B-A,\qquad
  \delta=\|K\langle A\rangle^{-\alpha}\|,\qquad
  M=\|\Theta_\alpha f\|_{\mathfrak M}.
\]
Subtracting $f(0)$, we may assume that $f(0)=0$.
The bound on the diagonal values of the kernel gives
\[
  |f(x)|\leq \frac{M}{1-\alpha}|x|^{1-\alpha}.
\]
By the Birman--Solomyak formula,
\[
  f(B)-f(A)=\iint_{\mathbb R^2}
  (\Theta_\alpha f)(x,y)\,dE_B(x)\,
  \bigl(\langle B\rangle^{-\alpha/2}K
        \langle A\rangle^{-\alpha/2}\bigr)\,dE_A(y).
\]
This formula also holds in the operator norm since $\Theta_\alpha f$
is a Schur multiplier.

Choose $R=\max\{1,(2\delta)^{1/(1-\alpha)}\}$ and put
\[
  T_A=(A^2+R^2I)^{1/2},\qquad T_B=(B^2+R^2I)^{1/2}.
\]
This choice ensures that
$\|K(A+\mathrm iRI)^{-1}\|\leq\delta R^{\alpha-1}\leq1/2$.
The identity
\[
  B+\mathrm iRI
  =\bigl(I+K(A+\mathrm iRI)^{-1}\bigr)(A+\mathrm iRI)
\]
implies that $\|T_BT_A^{-1}\|\leq2$ and $\|T_AT_B^{-1}\|\leq2$.
By interpolation, for $0\leq\beta\leq1$ we obtain
\[
  \|T_B^\beta T_A^{-\beta}\|\leq2^\beta,\qquad
  \|T_A^\beta T_B^{-\beta}\|\leq2^\beta.
\]
Moreover, applying the three-lines theorem to
$z\mapsto T_A^{-\alpha z}K T_A^{-\alpha(1-z)}$ gives
\[
  \|T_A^{-\alpha/2}K T_A^{-\alpha/2}\|
  \leq\|KT_A^{-\alpha}\|\leq\delta.
\]
Consequently,
\[
  \|T_B^{-\alpha/2}K T_A^{-\alpha/2}\|
  \leq 2^{\alpha/2}\delta.
\]

If $\delta\leq1/2$, then $R=1$. The last estimate and the double
operator integral formula give $\|f(B)-f(A)\|\leq2^{\alpha/2}M\delta$.

Now suppose that $\delta>1/2$, so that $R^{1-\alpha}=2\delta$.
Let $P$ and $Q$ be the spectral projections of $B$ and $A$,
respectively, corresponding to the set $\{|x|>R\}$. We first
estimate $P(f(B)-f(A))Q$. On this set,
\[
  (x^2+R^2)^{\alpha/4}
  \leq 2^{\alpha/4}\langle x\rangle^{\alpha/2}.
\]
Thus in the double operator integral for this block, we can replace
the weights $\langle B\rangle$ and $\langle A\rangle$ by $T_B$ and
$T_A$, respectively, at the cost of a factor of at most $2^{\alpha/2}$
in the estimate. Hence
\[
  \|P(f(B)-f(A))Q\|\leq C_\alpha M\delta.
\]

It remains to estimate the parts of the difference for which at least
one spectral variable has absolute value at most $R$. Put
$\beta=1-\alpha$. The growth estimate for $f$ and the comparison of
the powers of $T_A,T_B$ give
\[
  \|f(B)(I-Q)\|
  \leq \|f(B)T_B^{-\beta}\|\,
       \|T_B^\beta T_A^{-\beta}\|\,
       \|T_A^\beta(I-Q)\|
  \leq C_\alpha M R^\beta .
\]
Interchanging $A,B$ and taking adjoints gives the same estimate for
$(I-P)f(A)$. The norms of $f(A)(I-Q)$ and $(I-P)f(B)$ are bounded
directly by the growth estimate for $f$. Thus, for $Y=f(B)-f(A)$,
we have
\[
  \|(I-P)Y\|+\|Y(I-Q)\|\leq C_\alpha M R^\beta.
\]
The identity $Y=PYQ+(I-P)Y+PY(I-Q)$ and the relation
$R^\beta=2\delta$ now give
\[
  \|f(B)-f(A)\|
  \leq C_\alpha\|\Theta_\alpha f\|_{\mathfrak M}
                \|(B-A)\langle A\rangle^{-\alpha}\|.
\]
This proves $(1)\Rightarrow(2)$.

\emph{Extension to unbounded operators.}
Let $A$ and $K$ be self-adjoint, let
$\operatorname{Dom}\langle A\rangle^\alpha\subseteq\operatorname{Dom}K$,
and suppose that $K\langle A\rangle^{-\alpha}$ is bounded. Since $\alpha<1$,
$K$ is infinitesimally $A$-bounded, and $B=A+K$ is self-adjoint on
$\operatorname{Dom}A$. We show that the estimate in condition~2
holds with the same constant $L$.

Put $P_n=E_A([-n,n])$ and consider the bounded operators
\[
  A_n=AP_n,\qquad B_n=A_n+P_nKP_n.
\]
Since $P_n$ commutes with $A$, we have
\[
  (B_n-A_n)\langle A_n\rangle^{-\alpha}
  =P_n(K\langle A\rangle^{-\alpha})P_n.
\]
Hence $\|f(B_n)-f(A_n)\|\leq L\|K\langle A\rangle^{-\alpha}\|$
uniformly in $n$.

For every $u\in\operatorname{Dom}A$, we have
$A_nu\to Au$ and $B_nu\to Bu$. For the second limit, observe that
$P_nu\to u$ in the graph norm of $A$ and that $K$ is relatively
bounded with respect to $A$. Since \(A\) and \(B\) are self-adjoint
on \(\operatorname{Dom}A\), it follows that $A_n$ converges to $A$
and $B_n$ to $B$ in the strong resolvent sense.

The function $g(x)=f(x)/(x+\mathrm i)$ is bounded and continuous.
Hence for $u\in\operatorname{Dom}A$,
\[
  f(B_n)u=g(B_n)(B_n+\mathrm iI)u\longrightarrow f(B)u.
\]
Similarly, $f(A_n)u\to f(A)u$. Passing to the limit yields the
desired estimate for the difference on $\operatorname{Dom}A$.
The growth estimate for $f$ and spectral truncation show that this
domain is a core for both $f(A)$ and $f(B)$. Thus the difference
has a bounded extension satisfying the estimate in condition~2.

Finally, Theorem~3 gives the trace formula for every
$f\in\mathrm{ROL}_\alpha$. If the formula holds for a continuous
function with the usual trace on trace class operators for every admissible pair, then that
function satisfies condition~3 and hence, by the equivalence just
proved, belongs to $\mathrm{ROL}_\alpha$. This proves maximality.
\end{proof}

\section{A criterion for weighted integrability of the spectral shift function}

Let $0<\alpha<1$. For brevity, put
$w_\alpha(x)=\langle x\rangle^{-\alpha}$.
By Theorem~3, for each admissible pair $(A,K)$ the spectral shift function $\xi_{A+K,A}$
is integrable with respect to the weight $w_\alpha$. We determine which other weights have
this property for every admissible perturbation.

\begin{theorem}
\label{thm:optimal-weight}
Let $\omega$ be a nonnegative locally integrable function on $\mathbb R$. The following
conditions are equivalent.
\begin{enumerate}
\item For every admissible pair $(A,K)$,
\[
  \int_{\mathbb R}|\xi_{A+K,A}(x)|\,\omega(x)\,dx<\infty.
\]
\item For every admissible pair $(A,K)$ there exists a constant $c\in\mathbb R$ such that
\[
  \int_{\mathbb R}|\xi_{A+K,A}(x)+c|\,\omega(x)\,dx<\infty.
\]
\item There exists a constant $C<\infty$ such that
\[
  \omega(x)\leq Cw_\alpha(x)
  \qquad\text{almost everywhere on }\mathbb R.
\]
\end{enumerate}
If condition~3 fails, then for every $\varepsilon>0$ there is an admissible pair of
diagonal operators $(A,K)$ for which the integral in condition~2 is infinite for every
$c\in\mathbb R$. Moreover, $K$ can be chosen positive and compact with
\[
  \|K\|\leq\varepsilon,\;\;\;
  \|K\langle A\rangle^{-\alpha}\|_{\boldsymbol S_1}
  \leq\varepsilon.
\]
\end{theorem}

We first explain the role of the constant in condition~2. On smooth functions of compact
support the trace formula determines the spectral shift function up to an additive
constant. The following lemma recovers the function in Theorem~3 from any such
representative.

\begin{lemma}
\label{lem:ssf-normalization}
Let $(A,K)$ be an admissible pair, let $B=A+K$, and let
$\eta\in L^1_{\mathrm{loc}}(\mathbb R)$ be a real-valued function such that
\[
  \operatorname{Tr}\bigl(\varphi(B)-\varphi(A)\bigr)
  =\int_{\mathbb R}\varphi'(x)\eta(x)\,dx,
  \qquad \varphi\in C_c^\infty(\mathbb R).
\]
Then $\xi_{B,A}=\eta-c$ almost everywhere, where
\[
  c=\lim_{R\to\infty}\frac{1}{2R}\int_{-R}^{R}\eta(x)\,dx
   =\lim_{R\to\infty}
     \frac{\displaystyle\int_{-R}^{R}\eta(x)w_\alpha(x)\,dx}
          {\displaystyle\int_{-R}^{R}w_\alpha(x)\,dx}.
\]
Both limits exist, and this is the unique choice of the constant for which
$\eta-c\in L^1(\mathbb R,w_\alpha(x)\,dx)$.
\end{lemma}

\begin{proof}
By Theorem~3, the same trace formula holds for $\xi_{B,A}$. Thus the distributional
derivative of $\eta-\xi_{B,A}$ vanishes, and hence $\eta=\xi_{B,A}+c$ almost everywhere
for some constant $c$. Uniqueness follows since $\xi_{B,A}$ is integrable with respect to
the weight $w_\alpha$ and
$\int_{\mathbb R}w_\alpha(x)\,dx=\infty$.

It remains to compute $c$. Since $\alpha<1$, we have
\[
  \frac{1}{2R}\int_{-R}^{R}|\xi_{B,A}(x)|\,dx
  \leq
  \frac{\langle R\rangle^\alpha}{2R}
  \int_{\mathbb R}|\xi_{B,A}(x)|w_\alpha(x)\,dx
  \longrightarrow 0.
\]
Thus the mean of $\eta$ over $[-R,R]$ tends to $c$. The same holds for the weighted mean,
since the integrals $\int_{-R}^{R}\xi_{B,A}(x)w_\alpha(x)\,dx$ are bounded and
$\int_{-R}^{R}w_\alpha(x)\,dx\to\infty$.
\end{proof}

Thus, among all representatives for which the trace formula holds on
$C_c^\infty(\mathbb R)$, the function $\xi_{B,A}$ is characterized by the fact that its
means over $[-R,R]$ tend to zero. For the measure $\nu$ in the proof of Theorem~3 this
normalization gives
\[
  d\nu(x)=\xi_{B,A}(x)w_\alpha(x)\,dx.
\]
If $A$ and $B$ are bounded below, then $\xi_{B,A}=0$ almost everywhere below both spectra.
Indeed, the trace formula gives $\xi_{B,A}'=0$ in the sense of distributions on this
half-line, and integrability with respect to the weight $w_\alpha$ forces the resulting
constant to vanish.

To prove the theorem, we compute the spectral shift function for a pair of diagonal
operators. In one dimension, moving an eigenvalue from $a$ to $b>a$ gives the spectral
shift function $\mathbf 1_{[a,b)}$, since
\[
  \varphi(b)-\varphi(a)=\int_a^b\varphi'(x)\,dx.
\]
For $b<a$ we obtain $-\mathbf 1_{[b,a)}$, and for $b=a$ the function is zero.

Consider now the diagonal operators on $\ell^2$ given by
\[
  Ae_j=a_je_j,\qquad Ke_j=h_je_j,
\]
where $a_j\in\mathbb R$, $0\leq h_j\leq1$, and $A$ is defined on its natural domain.
Suppose that $\sum_j h_jw_\alpha(a_j)<\infty$. This sum is the trace norm of
$K\langle A\rangle^{-\alpha}$, so that $(A,K)$ is an admissible pair. We claim that
\begin{equation}
\label{eq:ssf-diagonal-intervals}
  \xi_{A+K,A}(x)=\sum_j\mathbf 1_{[a_j,a_j+h_j)}(x)
  \qquad\text{almost everywhere}.
\end{equation}

Denote the right-hand side by $\Xi$. For $a_j\leq x<a_j+h_j$ we have $|x-a_j|\leq1$, which
gives $w_\alpha(x)\leq 2^\alpha w_\alpha(a_j)$. By Tonelli's theorem,
\[
  \int_{\mathbb R}\Xi(x)w_\alpha(x)\,dx
  \leq 2^\alpha\sum_j h_jw_\alpha(a_j)<\infty.
\]
For $\varphi\in C_c^\infty(\mathbb R)$ the function $|\varphi'|/w_\alpha$ is bounded.
Hence the series in the following identity converges absolutely:
\[
  \operatorname{Tr}\bigl(\varphi(A+K)-\varphi(A)\bigr)
  =\sum_j\bigl(\varphi(a_j+h_j)-\varphi(a_j)\bigr)
  =\int_{\mathbb R}\varphi'(x)\Xi(x)\,dx.
\]
By Lemma~\ref{lem:ssf-normalization} we have $\Xi=\xi_{A+K,A}$ almost everywhere.
Formula~\eqref{eq:ssf-diagonal-intervals} also accounts for multiplicities. If the same
shift occurs $m$ times, the corresponding interval enters the sum with coefficient $m$.

\begin{proof}[Proof of Theorem~\ref{thm:optimal-weight}]
By Theorem~3, condition~3 implies condition~1. Taking $c=0$ shows that condition~1 implies
condition~2.

It remains to prove the converse implication. Suppose that $\omega/w_\alpha$ is not
essentially bounded, and fix $\varepsilon>0$. We construct a pair of diagonal operators as
follows. For each $n$ we choose a short interval $I_n$ and repeat the corresponding shift
$m_n$ times. Its total contribution to the trace norm of $K\langle A\rangle^{-\alpha}$
will be $\varepsilon 2^{-n}$, while its contribution to the integral with weight $\omega$
will exceed one.

Choose a Lebesgue point $a_n$ of $\omega$ such that
\[
  \omega(a_n)>\frac{2^{n+1}}{\varepsilon}\,w_\alpha(a_n).
\]
For an integer $m_n\geq n$, put
\[
  h_n=\frac{\varepsilon 2^{-n}}{m_n w_\alpha(a_n)},
  \qquad I_n=[a_n,a_n+h_n).
\]
Increasing $m_n$ makes $h_n$ arbitrarily small. Since $a_n$ is a Lebesgue point, we can
choose $m_n$ so that
\[
  h_n\leq\min\{1,\varepsilon 2^{-n}\},
  \qquad
  \frac{1}{h_n}\int_{I_n}\omega(x)\,dx
  \geq \frac{\omega(a_n)}{2}.
\]
Then
\[
  m_n h_n w_\alpha(a_n)=\varepsilon 2^{-n},
  \qquad
  m_n\int_{I_n}\omega(x)\,dx>1.
\]

Define $A$ and $K$ on the standard basis of $\ell^2$. Their diagonal entries are $a_1$ and
$h_1$, respectively, on the first $m_1$ basis vectors, $a_2$ and $h_2$ on the next $m_2$,
and so on. The operator $A$ is self-adjoint on its natural domain. The operator $K$ is
positive and compact because $h_n\to0$ and each block has finite multiplicity. Moreover,
\[
  \|K\|\leq\varepsilon,\qquad
  \|K\langle A\rangle^{-\alpha}\|_{\boldsymbol S_1}
  =\sum_{n\geq1}m_n h_n w_\alpha(a_n)=\varepsilon.
\]
By~\eqref{eq:ssf-diagonal-intervals},
\[
  \xi_{A+K,A}(x)=\sum_{n\geq1}m_n\mathbf 1_{I_n}(x).
\]

We show that no choice of the constant $c$ gives integrability with respect to the weight
$\omega$. Choose an integer $N>2|c|$. On every interval $I_n$ with $n>N$ we have
$\xi_{A+K,A}\geq m_n\geq n>2|c|$. Thus, almost everywhere on $\mathbb R$,
\[
  |\xi_{A+K,A}(x)+c|
  \geq \frac12\sum_{n>N}m_n\mathbf 1_{I_n}(x).
\]
This inequality also holds when the intervals overlap. Integration gives
\[
  \int_{\mathbb R}|\xi_{A+K,A}(x)+c|\,\omega(x)\,dx
  \geq \frac12\sum_{n>N}m_n\int_{I_n}\omega(x)\,dx
  =\infty.
\]
Thus condition~2 implies condition~3. The same construction proves the last assertion of
the theorem.
\end{proof}

In particular, for every $\gamma>0$ the weight
\[
  \langle x\rangle^{-\alpha}\bigl(\log(e+|x|)\bigr)^\gamma
\]
fails to satisfy condition~3. For power weights, a single pair rules out all exponents
$\beta<\alpha$.

\begin{example}
\label{ex:all-smaller-exponents}
For every $0<\alpha<1$ there exists an admissible pair of diagonal operators $(A,K)$ with
$K$ positive and compact such that $\xi_{A+K,A}$ takes only the values $0$ and $1$ and
\[
  \int_{\mathbb R}\xi_{A+K,A}(x)\langle x\rangle^{-\beta}\,dx
  =\infty
  \qquad\text{for all }\beta<\alpha.
\]
\end{example}

\begin{proof}
Take an orthonormal basis $(e_n)_{n\geq2}$ and put
\[
  Ae_n=a_ne_n,\qquad Ke_n=h_ne_n,\qquad
  a_n=n^{1/\alpha},\qquad h_n=\frac{1}{(\log(n+1))^2}.
\]
Since $h_n\to0$, the operator $K$ is positive and compact. Moreover,
\[
  \|K\langle A\rangle^{-\alpha}\|_{\boldsymbol S_1}
  =\sum_{n\geq2}h_n w_\alpha(a_n)
  \leq\sum_{n\geq2}\frac{1}{n(\log(n+1))^2}<\infty.
\]
By~\eqref{eq:ssf-diagonal-intervals}, the function $\xi_{A+K,A}$ is the characteristic
function of the union of the intervals $[a_n,a_n+h_n)$. These intervals are pairwise
disjoint since $a_{n+1}-a_n>1$ and $h_n<1$.

On each such interval $\langle x\rangle$ is comparable to $a_n$ with constants independent
of $n$. Thus, for each fixed $\beta\in\mathbb R$, the integral with weight
$\langle x\rangle^{-\beta}$ converges if and only if the following series converges:
\[
  \sum_{n\geq2}\frac{n^{-\beta/\alpha}}{(\log(n+1))^2}.
\]
The series converges for $\beta=\alpha$. If $\beta<\alpha$, choose $q$ such that
$\beta/\alpha<q<1$. For all sufficiently large $n$ the summand is at least $n^{-q}$, and
the series therefore diverges.
\end{proof}

In this example, both the intervals on which $\xi_{A+K,A}=1$ and the gaps on which it is
zero occur arbitrarily far to the right. Thus the normalized spectral shift function need
not even have an essential limit as $x\to+\infty$.

The same example shows that the constant in the estimate of Theorem~3 is sharp. Indeed,
Tonelli's theorem and the substitution $x=a_n+th_n$ give
\[
  \int_{\mathbb R}\xi_{A+K,A}(x)w_\alpha(x)\,dx
  =\sum_{n\geq2}\int_{a_n}^{a_n+h_n}w_\alpha(x)\,dx
  =\int_0^1\|K\langle A_t\rangle^{-\alpha}\|_{\boldsymbol S_1}\,dt.
\]
Since $A$ and $K$ are diagonal in the same basis, $H_t=K\langle A_t\rangle^{-\alpha}$.
Thus both inequalities in the weighted estimate are equalities, and the coefficient $1$ in
front of the last integral cannot be decreased.

\section{A description of $\mathrm{ROL}_\alpha$ in terms of operator Lipschitz functions}
\label{sec:description-T-alpha}

We defined the class $\mathrm{ROL}_\alpha$ by a condition on the weighted divided
difference of $f$. We now show that every function in this class has an explicit
representation in terms of a bounded operator Lipschitz function on the real line.

Let $\mathrm{OL}_b(\mathbb R)$ denote the space of bounded operator Lipschitz functions
with norm
\[
  \|g\|_{\mathrm{OL}_b}
  = \|g\|_\infty+\|g\|_{\mathrm{OL}},
\]
where $\|g\|_{\mathrm{OL}}$ is the least constant $L$ in the inequality
\[
  \|g(S)-g(T)\|\le L\|S-T\|
\]
for all bounded self-adjoint operators $S$ and $T$.

\begin{theorem}
\label{thm:description-T-alpha}
Let $0<\alpha<1$. A function $f$ belongs to $\mathrm{ROL}_\alpha$ if and only if it has
the form
\[
  f(x)=\langle x\rangle^{1-\alpha}
       g(\operatorname{arsinh}x),
  \qquad g\in\mathrm{OL}_b(\mathbb R).
\]
Moreover,
\[
  |f(0)|+\|\Theta_\alpha f\|_{\mathfrak M}
  \asymp_\alpha \|g\|_{\mathrm{OL}_b}.
\]
\end{theorem}
In particular, taking \(g\equiv1\) gives the unbounded function
\(f(x)=\langle x\rangle^{1-\alpha}\) in \(\mathrm{ROL}_\alpha\). For a given $f$, the
function $g$ is uniquely determined by
\[
  g(u)=(\cosh u)^{\alpha-1}f(\sinh u).
\]
To show that this function is operator Lipschitz, it suffices to estimate the divided
difference of $g$ uniformly on intervals of fixed length, as the following lemma shows.

\begin{lemma}
\label{lem:local-OL}
Let $g$ be a bounded function on $\mathbb R$ that is differentiable everywhere. If
\[
  L=\sup_{a\in\mathbb R}
  \|\mathfrak Dg\|_{\mathfrak M([a-3,a+3]^2)}<\infty,
\]
then $g\in\mathrm{OL}_b(\mathbb R)$ and
\[
  \|g\|_{\mathrm{OL}}\le C\bigl(L+\|g\|_\infty\bigr).
\]
\end{lemma}

\begin{proof}
By the criterion for operator Lipschitzness on the real line, it suffices to estimate the
Schur multiplier norm of $\mathfrak Dg$ on $\mathbb R^2$ (see~\cite{AP16}).

Choose $\chi\in C_c^\infty(-2,2)$ equal to one on $[-1,1]$. Put $k(t)=(1-\chi(t))/t$ for
$t\ne0$ and $k(0)=0$. Then
\[
  (\mathfrak Dg)(u,v)
  =\chi(u-v)(\mathfrak Dg)(u,v)
   +(g(u)-g(v))k(u-v).
\]
Since $k\in H^1(\mathbb R)$, its Fourier transform is integrable. Hence $k(u-v)$ is a
Schur multiplier, and the norm of the second term is at most $C\|g\|_\infty$.

To estimate the first term, partition the real line into the intervals $I_n=[n,n+1)$. On
the rectangle $I_n\times I_m$ this term vanishes unless $|n-m|\le2$. In that case both
intervals lie in a single interval of length~$6$. By the hypothesis of the lemma and the
integrability of $\widehat\chi$, the norm of the restriction to this rectangle is at most
$CL$. For fixed $n-m$, the projections of the rectangles onto each axis are pairwise
disjoint. The norm on the corresponding block diagonal is therefore at most $CL$.
Summation over the five possible values of $n-m$ gives the required estimate.
\end{proof}

\begin{proof}[Proof of Theorem~\ref{thm:description-T-alpha}]
Put $\beta=1-\alpha$. We first compare the divided differences of $f$ and $g$ on intervals
that correspond under the change of variables $x=\sinh u$. We use this comparison in both
directions.

\smallskip
\noindent
\emph{Change of variables on a single interval.}
Let $J=[-3,3]$, $a\in\mathbb R$, and $I=\sinh(a+J)$. We show that if $f$ and $g$ are
everywhere differentiable and satisfy $f(\sinh u)=(\cosh u)^\beta g(u)$, then
\begin{align}
  &\sup_{u\in a+J}|g(u)|
    +\|\mathfrak Dg\|_{\mathfrak M((a+J)^2)}
  \notag\\
  &\hspace{12mm}\asymp_\alpha
    \sup_{x\in I}\langle x\rangle^{-\beta}|f(x)|
    +\|\Theta_\alpha f\|_{\mathfrak M(I^2)} .
  \label{eq:local-change-T-alpha}
\end{align}
The constants are independent of the position of the interval.

To see this, put $R=\cosh a$ and rescale the change of variables by $R$:
\[
  \phi(t)=\frac{\sinh(a+t)}{R},
  \qquad
  r(t)=\phi'(t)=\frac{\cosh(a+t)}{R}.
\]
On $J$ we have $e^{-3}\le r(t)\le e^3$. If $h(z)=R^{-\beta}f(Rz)$, then
\[
  g(a+t)=r(t)^{-\beta}h(\phi(t)).
\]
The first two derivatives of $\phi$, $\phi^{-1}$, and $r^{\pm\beta}$ are bounded uniformly
in $a$ on their respective intervals and on fixed neighborhoods of those intervals. For
$\phi^{-1}$ this follows from the lower bound for $\phi'=r$.

On an interval of bounded length these bounds imply a uniform bound for the Schur
multiplier norm of the divided difference. Indeed, after multiplying a smooth extension by
a cutoff function, it suffices to apply the inequality
\[
  \|\mathfrak Dq\|_{\mathfrak M}
  \le C\int_{\mathbb R}|\xi\widehat q(\xi)|\,d\xi
  \le C\bigl(\|q'\|_2+\|q''\|_2\bigr),
  \qquad q\in C_c^2(\mathbb R).
\]
By the product and chain rules for divided differences, passing from $h$ to $g(a+\cdot)$
or conversely increases the sum of the supremum norm of the function and the Schur
multiplier norm of its divided difference by at most a constant factor.

It remains to pass from $h$ back to $f$. We have
\[
  (\mathfrak Dh)(z,w)=R^\alpha(\mathfrak Df)(Rz,Rw).
\]
For $x\in I$ the ratio $\langle x\rangle/R$ lies between $e^{-3}$ and $e^3$. Hence, on
$I^2$, replacing the factor $R^\alpha$ by
$\langle x\rangle^{\alpha/2}\langle y\rangle^{\alpha/2}$
changes the multiplier norm by at most a constant factor. This
proves~\eqref{eq:local-change-T-alpha}.

\smallskip
\noindent
\emph{Necessity.}
Let $f\in\mathrm{ROL}_\alpha$ and $M=\|\Theta_\alpha f\|_{\mathfrak M}$. Estimating the
kernel on the diagonal gives
\[
  |f'(x)|\le M\langle x\rangle^{-\alpha}.
\]
Integrating, we obtain
\[
  |f(x)|\le C_\alpha\bigl(|f(0)|+M\bigr)
                       \langle x\rangle^\beta.
\]
It follows that the function $g(u)=(\cosh u)^{-\beta}f(\sinh u)$ is bounded.
By~\eqref{eq:local-change-T-alpha} the same bound, uniform in $a$, holds for the norm of
$\mathfrak Dg$ on $(a+J)^2$. By Lemma~\ref{lem:local-OL},
\[
  \|g\|_{\mathrm{OL}_b}
  \le C_\alpha\bigl(|f(0)|+M\bigr).
\]

\smallskip
\noindent
\emph{Sufficiency.}
Suppose now that $g\in\mathrm{OL}_b(\mathbb R)$, and put $N=\|g\|_{\mathrm{OL}_b}$ and
$f(x)=\langle x\rangle^\beta g(\operatorname{arsinh}x)$.
Every operator Lipschitz function on the real line is differentiable everywhere, and hence
so is $f$. Moreover,
\[
  |f(x)|\le N\langle x\rangle^\beta.
\]
It follows from~\eqref{eq:local-change-T-alpha} that
$\|\Theta_\alpha f\|_{\mathfrak M(I^2)}\le C_\alpha N$
on each interval $I=\sinh(a+J)$. We now pass from these intervals to the whole line.

Put
\[
  \Delta_0=\{x:|x|<2\},\qquad
  \Delta_n=\{x:2^n\le |x|<2^{n+1}\},\quad n\ge1.
\]
First suppose that $|n-m|\le1$. If either index is zero, then
$\Delta_n\cup\Delta_m\subset[-4,4]\subset\sinh J$, and the estimate follows from the one
already obtained. Otherwise put $R=2^{\min(n,m)}$. On either half-line the points under
consideration have absolute values between $R$ and $4R$. Since
\[
  \operatorname{arsinh}(4R)-\operatorname{arsinh}R
  \le \log 4,
\]
the portions of $\Delta_n$ and $\Delta_m$ on the same half-line are contained in a single
interval $\sinh(a+J)$.

For points of opposite signs, write $x=\pm Rs$ and $y=\mp Rt$, where $1\le s,t\le4$. The
kernel
\[
  \frac1{s+t}=\int_0^\infty e^{-vs}e^{-vt}\,dv
\]
has Schur multiplier norm at most $1/2$. The weights in $\Theta_\alpha f$ contribute a
factor of order $R^\alpha$, the values of $f$ are bounded by $C_\alpha N R^\beta$, and the
denominator $x-y$ contributes a factor of order $R^{-1}$. Since $\alpha+\beta=1$, we
obtain the bound $C_\alpha N$ for points of opposite signs as well.

Finally, suppose that $n\ge m+2$. On $\Delta_n\times\Delta_m$ we have
$|y/x|\le 2^{-(n-m-1)}\le1/2$. We use the expansion
\[
  \frac1{x-y}=\frac1x\sum_{j=0}^\infty (y/x)^j.
\]
After multiplication by the weights and by $f(x)-f(y)$, each term of the series splits
into two products of functions of separate variables. For \(j=0\) the growth estimate for
\(f\) bounds the norms of the two terms, respectively, by
\[
  C_\alpha N\,2^{-\alpha(n-m)/2},
  \qquad
  C_\alpha N\,2^{-(1-\alpha/2)(n-m)}.
\]
For $j\ge1$ there is an additional factor $2^{-j(n-m-1)}$. Summing over $j$ and using the
symmetry of the kernel, we obtain
\[
  \|\Theta_\alpha f\|_{\mathfrak M(\Delta_n\times\Delta_m)}
  \le C_\alpha N\,2^{-\alpha|n-m|/2},
  \qquad |n-m|\ge2.
\]

For fixed $n-m$, the norm on the corresponding block diagonal does not exceed the supremum
of the norms of its blocks. The last bound is summable in $n-m$. Together with the
estimate for $|n-m|\le1$, this gives
\[
  \|\Theta_\alpha f\|_{\mathfrak M}\le C_\alpha N.
\]
Thus $f\in\mathrm{ROL}_\alpha$. Since $|f(0)|=|g(0)|\le N$, this also proves the equivalence
of the norms.
\end{proof}

Theorem~\ref{thm:description-T-alpha} yields functions of class $\mathrm{ROL}_\alpha$ from
functions in the classical inhomogeneous Besov space $B^1_{\infty,1}(\mathbb R)$.
Membership in this space can be tested using second differences. For a bounded continuous
function $g$, one of the equivalent norms is
\[
  \|g\|_\infty+
  \int_0^1
  \frac{\displaystyle\sup_{|h|\le t}
    \|g(\cdot+h)-2g+g(\cdot-h)\|_\infty}{t^2}\,dt.
\]

\begin{corollary}[A sufficient condition in terms of a Besov space]
\label{cor:besov-T-alpha}
Let $0<\alpha<1$ and $g\in B^1_{\infty,1}(\mathbb R)$. Then the function
  $f(x)=\langle x\rangle^{1-\alpha}g(\operatorname{arsinh}x)$
satisfies the trace formula of Theorem~$3$. Moreover,
  $\|\Theta_\alpha f\|_{\mathfrak M}
  \le C_\alpha\|g\|_{B^1_{\infty,1}}.$
\end{corollary}

\begin{proof}
By Peller's theorem,
$\|g\|_{\mathrm{OL}_b}\le C\|g\|_{B^1_{\infty,1}}$;
see Theorem~1.6.1 in~\cite{AP16}. Applying Theorem~\ref{thm:description-T-alpha}, we
obtain $f\in\mathrm{ROL}_\alpha$ and the required estimate.
\end{proof}

\par\noindent 
A.~B.~Aleksandrov and V.~V.~Peller,
\emph{Operator Lipschitz functions},
Russian Math. Surveys \textbf{71}:4 (2016), 605--702.
DOI: 10.1070/RM9729.

\par\noindent 
V.~V.~Peller,
\emph{Besov spaces in operator theory},
Russian Math. Surveys \textbf{79}:1 (2024), 1--52.
DOI: 10.4213/rm10140e.

\par\bigskip
{\footnotesize
 \noindent (I.~Zhukov) \textsc{Saint Petersburg Department of Steklov Mathematical Institute, 27 Fontanka, St. Petersburg, 191023, Russia.}\par}

\end{document}